\documentclass[runningheads,envcountsame]{llncs}
\usepackage[T1]{fontenc}
\usepackage{lmodern}
\usepackage{amsmath,amssymb,mathtools}
\usepackage{booktabs,array,multirow}
\usepackage{algorithm}
\usepackage[noend]{algpseudocode}
\usepackage{enumitem}
\usepackage{microtype}
\usepackage{xcolor}
\usepackage[square,comma,numbers,sort&compress]{natbib}
\usepackage[colorlinks=true,linkcolor=blue!50!black,citecolor=blue!50!black,urlcolor=blue!50!black]{hyperref}
\providecommand{\doi}[1]{\url{https://doi.org/#1}}

\def\bbF{\mathbb F}

\def\bbP{\mathbb P}

\def\cB{\mathcal B}

\def\cD{\mathcal D}

\def\cN{\mathcal N}
\def\cO{\mathcal O}

\def\fS{\mathfrak S}

\newcommand{\sgn}{\mathfrak{sgn}}
\newcommand{\inj}{\mathfrak{inj}}

\allowdisplaybreaks

\newcommand{\remove}[1]{}

\newcolumntype{P}[1]{>{\raggedright\arraybackslash}p{#1}}

\newcommand{\Sstar}{S^{*}}
\newcommand{\Disc}{\operatorname{Disc}}
\newcommand{\Jac}{\operatorname{Jac}}
\newcommand{\Res}{\operatorname{Res}}

\newcommand{\Pb}{\overline{P}}

\begin{document}
\title{Elligator Prime in Genus Two:\\ Injective Encodings to Hyperelliptic Curves\\ and Their Jacobians}
\titlerunning{Elligator Prime in Genus Two}
\author{Mojtaba Fadavi \and David Jao}
\authorrunning{M. Fadavi and D. Jao}
\institute{Department of Combinatorics \& Optimization, University of Waterloo,\\
200 University Ave.\ W, Waterloo, ON N2L 3G1, Canada\\
\email{\{mfadavi,djao\}@uwaterloo.ca}}

\maketitle
\begin{abstract}
Injective encodings map field elements to points of a curve so that every point in the image has exactly one
preimage, and the preimage can be recovered efficiently. For elliptic curves, the recent Elligator Prime
construction builds such encodings without any assumption on rational torsion.
For hyperelliptic curves of genus two, however, the known injective encodings apply only to special families,
which rely on extra symmetries, in most cases force points of order two in the Jacobian, and require congruence
conditions on the field size.

% For hyperelliptic curves of genus
% two, however, the known injective encodings apply only to special families, which rely on extra symmetries and in
% most cases force points of order two in the Jacobian.

In the spirit of Icart's encoding, we intersect a hyperelliptic curve of genus two with a one-parameter family of
curves that touch it three times at a fixed point; the remaining intersections are the roots of a cubic, and one quadratic character decides when exactly one of them is rational. The fixed point must be \emph{admissible}: a rational point satisfying one explicit algebraic condition. This approach yields
\begin{enumerate}[label=(\roman*),leftmargin=18pt,itemsep=2pt,topsep=2pt]
\item an injective encoding into hyperelliptic curves of genus two, with about half of the rational points in the image and an efficient inverse;
\item an injective encoding onto about one eighth of the elements of the Jacobians of these curves, with an efficient inverse;
\item a polynomial-time search for the admissible points of a given curve, and a construction of curves together with an admissible point.
\end{enumerate}
The construction requires no assumption on rational $2$-torsion in the Jacobian and applies to both odd- and even-degree models, including curves without a rational Weierstrass point.
% The construction needs neither rational torsion in the Jacobian nor a special form of hyperelliptic curve, and it also applies to hyperelliptic curves without a rational Weierstrass point.
\end{abstract}

\setcounter{tocdepth}{2}
\makeatletter
\let\l@title\@gobbletwo
\let\l@author\@gobbletwo
\makeatother
\tableofcontents
% \clearpage
%======================================================================
\section{Introduction}\label{sec:intro}
%======================================================================

Hyperelliptic curves generalize elliptic curves, and the Jacobians of their curves of small genus provide
finite abelian groups in which the discrete logarithm problem is believed to be hard for classical computers.
Koblitz proposed hyperelliptic curve cryptography in 1989~\cite{JC:Koblitz89}, building on Cantor's algorithm
for arithmetic in the Jacobian~\cite{Cantor87}. By Weil's theorem, the group $\Jac(C)(\bbF_q)$ of rational divisor classes of degree zero of a curve $C$ of genus
$g$ over $\bbF_q$ satisfies
\[
(\sqrt q-1)^{2g}\le|\Jac(C)(\bbF_q)|\le(\sqrt q+1)^{2g}.
\]

The resistance of $\Jac(C)(\bbF_q)$ to generic attacks on the discrete logarithm problem (DLP) is governed by
its largest prime-order subgroup. The Pohlig--Hellman reduction~\cite{PohligHellman78} reduces the DLP to
subgroups of prime order $\ell$, where Pollard's rho method~\cite{Pollard78} solves it in an expected
$O(\sqrt\ell)$ group operations, which is optimal in the generic group model~\cite{Nechaev94,EC:Shoup97}. One
therefore seeks Jacobians of order $h\ell$ with $\ell$ prime and a small cofactor $h$. Index-calculus algorithms
exploit the structure of the Jacobian and gain on generic attacks as the genus grows: Gaudry's algorithm runs in
heuristic time $\tilde O(q^2)$ for fixed genus~\cite{EC:Gaudry00}, and large-prime
variations~\cite{AC:Theriault03,GTTD07} reduce this to $\tilde O(q^{2-2/g})$, which beats the generic bound
$O(q^{g/2})$ for $g\ge3$. In genus three the situation is worse: for many curves, the DLP can be solved in time
$\tilde O(q)$~\cite{Diem06,Diem11,JC:Smith09}. In genus two, curves whose Jacobians have prime or almost-prime
order are found by point counting~\cite{GaudrySchost12,AC:GauKohSmi11}, and with Kummer-surface arithmetic they
are competitive with elliptic curves in practice~\cite{JC:BCHL16}.

Like elliptic curves, genus-two curves are broken by Shor's algorithm~\cite{shor}, which solves the DLP in any
finite abelian group in polynomial time on a quantum computer. They nevertheless reappear in post-quantum
cryptography through isogenies between abelian surfaces~\cite{PQCRYPTO:FlyTi19}, which are also at the heart of
the attack that broke SIDH~\cite{EC:CasDec23}. Curves of genus two thus remain relevant in both classical and
post-quantum cryptography.

Many protocols need to map field elements to points of a curve. \emph{Encoding functions} do this
deterministically: they map elements of a finite field $\bbF_q$, or of a subset of it, to rational points of a
curve. For elliptic curves they underlie hashing to curves, password-authenticated key exchange and private set
intersection~\cite{BF,BMO,Jablon,PSI}. Their study began with Schoof's question of finding rational points in
deterministic polynomial time~\cite{schoof}. Ska{\l}ba~\cite{Skalba} answered it with an explicit identity, which
became the cornerstone of the Shallue--van de Woestijne--Ulas (SWU) encodings~\cite{SW,Ulas,Brier}, and Icart later
gave a simpler encoding for $q\equiv2\pmod3$~\cite{C:Icart09}.

% Many protocols need to map field elements to points of a curve. \emph{Encoding functions} do this
% deterministically: they map elements of a finite field $\bbF_q$, or of a subset of it, to rational points of a
% curve. For elliptic curves they underlie hashing to curves, password-authenticated key exchange and private set
% intersection  \cite{BF,BMO,Jablon,PSI}. Their study began with Schoof's question of finding rational points in deterministic polynomial time~\cite{schoof}. Ska{\l}ba~\cite{Skalba} gave the first deterministic solution, which became the cornerstone of the Shallue--van de Woestijne--Ulas (SWU) encodings~\cite{SW,Ulas,Brier}; Icart's encoding~\cite{C:Icart09} followed.

\emph{Injective} encodings with efficient inversion serve a further purpose. Following Elligator~\cite{Elligator},
a point on an elliptic curve can then be represented by its unique preimage, which on a suitable domain is
indistinguishable from a uniformly random bit string. Such encodings were long restricted to elliptic curves with
rational torsion of order two, three or four~\cite{Elligator,Fa,FJT}, until Elligator Prime~\cite{ElligatorPrime}
removed the torsion assumption with a \emph{four-branch principle}.
% Such encodings were long restricted to elliptic curves with
% rational torsion of order two, three or four~\cite{Elligator,Fa,FJT}, until Elligator Prime~\cite{ElligatorPrime}
% removed the torsion assumption with a \emph{four-branch principle}: four candidate abscissas, arranged in two pairs
% exchanged by a fixed-point-free involution, whose quadratic characters multiply to $-1$.

For curves of genus two, encodings were developed in parallel.
Ulas extended Ska{\l}ba-type identities to curves
$y^2=x^n+ax+b$~\cite{Ulas}, and Kammerer, Lercier and
Renault~\cite{PAIRING:KamLerRen10} encoded to families whose
equations can be solved by radicals. These encodings are not
injective, except on the one-parameter family of quasiquadratic
curves $y^2=x^{2d}+x^d+a$.
Fouque and Tibouchi~\cite{PAIRING:FouTib10} gave an injective
encoding to odd curves, $f(-x)=-f(x)$, with $q\equiv 3\pmod{4}$,
and extended it to an injective encoding into their Jacobians.
Farashahi et al.~\cite{FS} showed how well-distributed encodings
give indifferentiable hashing into the Jacobian.
Seck et al.~\cite{AFRICACRYPT:SBDK17,AFRICACRYPT:SecDia18}
later adapted Elligator~2 to a few special families.
The encodings to odd curves and those of Seck and Diarra
rest on a M\"obius involution permuting the roots of $f$,
and the corresponding Jacobians generally have a rational
point of order two. The quasiquadratic family imposes no
such requirement, but in genus two it requires
$q\equiv 2\pmod{3}$. All these injective encodings rely
on special forms of the defining polynomial.
This raises the following question.

\begin{center}
\emph{Can the mechanism of Elligator Prime be carried to
genus-two curves without imposing a special form on their
defining equation?}
\end{center}

In this paper we answer this question affirmatively for
curves with an admissible point, by replacing the abscissa
with a function of degree three.

\paragraph{Our contribution.} Elligator Prime works with the abscissa, a function of degree two. It arranges four
candidate abscissas into two pairs, $\{X_A(t),X_A(\sigma(t))\}$ and $\{X_B(t),X_B(\sigma(t))\}$; an odd-parity
identity forces exactly one pair to contain exactly one valid abscissa, and the sign of $y$ records which pair was
used. The parity guarantees a valid candidate; the sign bit and the second pair are needed only because a valid
abscissa carries two points. For hyperelliptic curves of genus two, we keep the parity but replace the abscissa by a function of degree
three, built in the spirit of Icart.
%, whose selected fibre contains a single rational point; this makes the sign bit and the second pair unnecessary.

Icart's encoding to elliptic curves~\cite{C:Icart09} intersects a curve $y^2=x^3+ax+b$ with a one-parameter family
of lines $y=ux+v(u)$. Each line meets the curve in three points, given by the roots of a cubic, and the choice of
$v(u)$ makes this cubic a pure cube, so that for $q\equiv2\pmod3$ it has exactly one rational root. Each parameter
thus produces exactly one point.

We carry this idea over to a curve $C:y^2=f(x)$ with $\deg f\in\{5,6\}$, and fix a rational point
$P=(x_0,y_0)$ that is not a Weierstrass point, that is, $y_0\ne0$. A line meets $C$ in up to six points, too many
for a cubic, so we use curves that absorb three of the intersections at a fixed point. We choose a cubic $A$ with
$A^2\equiv f(x_0+X)\pmod{X^3}$, and attach to each $t\in\bbF_q$ the plane curve
\[
\Gamma_t:\ y=t(x-x_0)^3-A(x-x_0).
\]
Every $\Gamma_t$ passes through $\Pb=(x_0,-y_0)$, and the condition on $A$ makes it meet $C$ there with
multiplicity at least three. Indeed, when we substitute $\Gamma_t$ into the equation of $C$, we obtain
\[
\bigl(tX^3-A(X)\bigr)^2-f(x_0+X)=X^3\,Q_t(X),\qquad X=x-x_0,
\]
with a cubic $Q_t$. As for Icart, we are left with the roots of a cubic: the other intersection points are the
points $\bigl(x_0+r,\ tr^3-A(r)\bigr)$ for the roots $r$ of $Q_t$.
We then replace Icart's pure cube by two ingredients. First, we detect the unique root instead of forcing it: by
Stickelberger's theorem, a separable cubic over $\bbF_q$ with non-square discriminant has exactly one rational
root, so whenever $\chi(\Disc Q_t)=-1$ the parameter $t$ yields exactly one rational point, for every odd $q$.
Second, since $\Gamma_t$ depends linearly on $t$, we can recover the parameter from the point by solving
$y=tr^3-A(r)$ for $t$. This gives the inverse
\[
u_P=\frac{A(x-x_0)+y}{(x-x_0)^3},
\]
a function of degree three with a triple pole at $P$, whose fibre $u_P^{-1}(t)$ consists of the points produced
by $t$; this is what makes our encoding injective, whereas Icart's encoding can have up to four preimages.

For the parameters with $\chi(\Disc Q_t)=1$, we borrow the parity argument of the simplified SWU
encoding~\cite{Brier} and, as in Elligator Prime~\cite{ElligatorPrime}, pair the parameters by an involution
$\sigma$ without rational fixed points, so that the character has odd parity along every pair:
\[
\underbrace{u_P^{-1}(t),\ u_P^{-1}(\sigma(t))}_{\text{exactly one fibre contains a single rational point}}.
\]
Since the selected point is unique, we need neither a sign bit nor a second pair. We call this the
\emph{two-branch principle}.

For our family, we express it as three explicit polynomial equations in $P$, in the
$X^3$-coefficient $a_3$ of $A$, which the condition $A^2\equiv f(x_0+X)\pmod{X^3}$ leaves free, and in the
non-square $D$ that defines $\sigma(t)=D/t$. These equations amount to a single algebraic condition on $P$, and we
call a point satisfying it \emph{admissible}. When $C$ has an admissible point, we obtain:
\begin{enumerate}[label=(\roman*),leftmargin=*]
\item an injective encoding $\iota_P:\{0,1,\dots,\frac{q-1}{2}\}\to C(\bbF_q)$ whose inverse is computed from $u_P$, together with explicit algorithms for encoding and decoding;
\item a way to find the admissible points of a given curve by one resultant, and to construct curves together
with an admissible point;
\item an injective encoding of pairs of field elements into $\Jac(C)(\bbF_q)$, together with explicit algorithms for encoding and decoding;
\item as an application, a Diffie--Hellman key exchange in $\Jac(C)(\bbF_q)$ whose public keys are
indistinguishable from uniformly random strings.
\end{enumerate}
Our construction also applies to curves without a rational Weierstrass point, which have no model of odd degree.

\paragraph{Organization.} Section~\ref{sec:prelim} collects background. Section~\ref{sec:principle} proves the
two-branch principle. Section~\ref{sec:genus2} derives the encoding, proves that it is injective and gives its
inverse, and explains how to find its parameters. Section~\ref{sec:jac} lifts the encoding to the Jacobian,
and Section~\ref{sec:impl} reports experiments in Magma and compares our encoding with earlier ones.

\paragraph{Notation.} Throughout the paper, $q$ is a power of an odd prime $p$, $\overline{\bbF}_q$ is an algebraic closure of $\bbF_q$, and $\chi$ is the quadratic character of $\bbF_q^*$, that is, $\chi(x)=1$ if $x$ is a non-zero square and $\chi(x)=-1$ otherwise, extended by $\chi(0)=0$. For a finite set $Y$, we write $|Y|$ for its cardinality, and for a real number $x$ we write $x^+=\max(x,0)$. Let $Z_q=\{-\frac{q-1}{2},\dots,\frac{q-1}{2}\}$, and let $\Sstar=\{0,1,\dots,\frac{q-1}{2}\}$ be the set of absolute values of its elements. We fix an efficiently computable and invertible bijection $\inj:Z_q\to\bbF_q$ with $\inj(-m)=-\inj(m)$; we put $\sgn(x)=1$ if $\inj^{-1}(x)>0$ and $\sgn(x)=-1$ otherwise, and for a non-zero square $u$ we let $\sqrt u$ be the root with $\sgn(\sqrt u)=1$. The restriction of a map $e:T\to S$ to a subset $\cB\subseteq T$ is denoted $e|_{\cB}$. Polynomials are written in an indeterminate $X$, and $\tilde O$ hides factors polynomial in $\log q$.
%======================================================================
\section{Preliminaries}\label{sec:prelim}
%=====================================================================
Every curve of genus two over $\bbF_q$ is hyperelliptic and has a plane
model
\begin{equation}\label{eq:curve}
C:\ y^2=f(x),\qquad f\in\bbF_q[x]\ \text{squarefree},\qquad \deg f\in\{5,6\},
\end{equation}
in which the unique degree-two map to $\bbP^1$ is the abscissa $(x,y)\mapsto x$. We write $f_6$ for the
coefficient of $x^6$. If $\deg f=5$, the model is called \emph{imaginary}, and its smooth projective model has a
single point at infinity, $\infty$. If $\deg f=6$, it has two points at infinity, rational if $f_6$ is a square and
conjugate over $\bbF_{q^2}$ otherwise; 
% The function $y/x^3$ on $C$ satisfies \[
% \Bigl(\frac{y}{x^3}\Bigr)^2=\frac{f(x)}{x^6}=f_6+\frac{f_5}{x}+\dots+\frac{f_0}{x^6},\]
% and $1/x$ vanishes at both points at infinity, so $y/x^3$ takes there the two values $w$ with $w^2=f_6$, one at
% each point. We write $\infty_w$ for the point at which $y/x^3$ takes the value $w$. Both points are rational if
% $f_6$ is a square, and conjugate over $\bbF_{q^2}$ otherwise. On an imaginary model we put $\infty_0=\infty$.
we write $\infty_w$ for the one at which $y/x^3$ takes the value
$w=\pm\sqrt{f_6}$, and $\infty_0=\infty$ on an imaginary model. The set $C(\bbF_q)$
consists of the affine $\bbF_q$-solutions and the rational points
at infinity, and the Hasse--Weil bound gives
\[
q+1-4\sqrt q\leq |C(\bbF_q)|\leq q+1+4\sqrt q.
\]
The hyperelliptic involution sends
$P=(x_0,y_0)$ to $\Pb=(x_0,-y_0)$ and $\infty_w$ to $\infty_{-w}$; its fixed points, the \emph{Weierstrass points},
are the points $(\theta,0)$ with $f(\theta)=0$, and $\infty$ if $\deg f=5$. A model of odd degree exists if and only if $C$ has a rational Weierstrass point.

A non-constant morphism $u:C\to\bbP^1$ has a \emph{degree}
$\deg u$: every geometric fibre $u^{-1}(t)$,
$t\in\bbP^1(\overline{\bbF}_q)$, contains $\deg u$ points counted
with multiplicity. In particular, $\deg u$ equals the number of
poles of $u$, counted with multiplicity.

% A non-constant function $u$ on $C$ defines a map $u:C\to\bbP^1$, sending its poles to $\infty$; the number of
% points in a fibre $u^{-1}(t)$, counted with multiplicity, is the same for all $t$ and equals the number of poles
% of $u$, counted with multiplicity. This number is the \emph{degree} of $u$.
 For a divisor $\cD$,
$L(\cD)$ is the space of functions $\psi$ with $\psi=0$ or $\mathrm{div}(\psi)+\cD\ge0$, and by Riemann--Roch
$\dim_{\bbF_q} L(\cD)=\deg\cD-1$ if $\deg\cD>2$. For further details we refer to~\cite{Avanzi}.

% For a divisor $\cD$ defined over $\bbF_q$, let
% \[
% L(\cD)=\{0\}\cup
% \{\psi\in\bbF_q(C)^\times:\mathrm{div}(\psi)+\cD\geq 0\}.
% \]
% By Riemann--Roch, $\dim_{\bbF_q} L(\cD)=\deg\cD-1$ if
% $\deg\cD>2$. For further details, we refer to~\cite{Avanzi}.

\paragraph{Cubics over finite fields.}\label{sec:cubics} For a cubic $Q(X)=aX^3+bX^2+cX+d\in\bbF_q[X]$ we use the discriminant
\begin{equation}\label{eq:disc}
\Disc(Q)=b^2c^2-4ac^3-4b^3d-27a^2d^2+18abcd .
\end{equation}
If $a=0$, formula~\eqref{eq:disc} becomes $b^2(c^2-4bd)$, that is, $b^2$ times the discriminant of $bX^2+cX+d$.

More generally, let $Q\in\bbF_q[X]$ be squarefree of degree $d\ge2$, with leading coefficient $a$ and roots
$r_1,\dots,r_d\in\overline{\bbF}_q$. The Frobenius map $\varphi\colon z\mapsto z^q$ permutes the roots, and we write $\pi_Q\in\fS_d$ for the
permutation with $\varphi(r_i)=r_{\pi_Q(i)}$, where $\fS_d$ is the symmetric group of all permutations of
$d$ letters.
Clearly, the roots of $Q$ in $\bbF_q$ are the fixed points of $\pi_Q$. Recall that
a permutation is \emph{even} if it is a product of an even number of transpositions, equivalently if it has an even
number of inversions, and \emph{odd} otherwise; its \emph{sign} $\operatorname{sign}(\pi)$ is $1$ if $\pi$ is even
and $-1$ if $\pi$ is odd. The element
\[
\delta=a^{d-1}\prod_{i<j}(r_i-r_j)\quad\text{satisfies}\quad \delta^2=\Disc(Q)\in\bbF_q^*
\quad\text{and}\quad \varphi(\delta)=\operatorname{sign}(\pi_Q)\,\delta,
\]
because $\varphi$ permutes the factors $r_i-r_j$ and reverses the sign of one factor for each inversion of
$\pi_Q$. Since the square roots of $\Disc(Q)$ are $\pm\delta$, the discriminant is a square in $\bbF_q$ if and only
if $\delta$ is fixed by $\varphi$, that is, if and only if $\pi_Q$ is an even permutation. Hence
\[
\chi\bigl(\Disc(Q)\bigr)=\operatorname{sign}(\pi_Q),
\]
which is Stickelberger's theorem~\cite{Swan62}. In particular, if a separable cubic $Q$ satisfies
$\chi(\Disc(Q))=-1$, then $\pi_Q$ is a transposition, so $Q$ factors as a linear times an irreducible quadratic and
has exactly one root in $\bbF_q$.

\paragraph{Involutions.} A M\"obius transformation $\rho(x)=\frac{\alpha x+\beta}{\gamma x+\eta}$ over $\bbF_q$ is
an involution if and only if $\alpha+\eta=0$. If an involution has no rational fixed point, it does not fix
$\infty$ and has the form $t\mapsto \omega+D'/(t-\omega)$ with $\omega\in\bbF_q$ and $D'$ a non-square, so it is conjugate by a
translation to $t\mapsto D'/t$. We fix a non-square $D\in\bbF_q^*$ and the involution $\sigma(t)=D/t$ of
$\bbP^1(\bbF_q)=\bbF_q\cup\{\infty\}$, with $\sigma(0)=\infty$ and $\sigma(\infty)=0$. It splits $\bbP^1(\bbF_q)$ into the orbit $\{0,\infty\}$ and the $(q-1)/2$ orbits $\{t,D/t\}$ with $t\in\bbF_q^*$, each of which contains exactly one non-zero square. For further details we refer to~\cite{Hirschfeld}.

\paragraph{Encodings.} Let $e:T\to C(\bbF_q)$ be an encoding with
$T\subseteq\bbP^1(\bbF_q)$ and image $\mathcal R=e(T)$. The fibre of $P\in\mathcal R$ is $e^{-1}(P)=\{t\in T:e(t)=P\}$, and the sizes of the
fibres determine how the output of $e$ is distributed. The encoding is \emph{uniform $\ell{:}1$} if every point of
$\mathcal R$ has exactly $\ell$ preimages, and \emph{injective} if $\ell=1$. Equivalently, $e$ is uniform exactly when the
statistical distance
\[
\Delta(e)=\frac12\sum_{P\in\mathcal R}\left|\frac{|e^{-1}(P)|}{|T|}-\frac1{|\mathcal R|}\right|
\]
between its output on uniform inputs and the uniform distribution on $\mathcal R$ vanishes. Also, $e$ is called \emph{$\varepsilon$-regular} if $\Delta(e)\le\varepsilon$~\cite{Brier}. An injective encoding is
\emph{invertible} if its inverse $\mathcal R\to T$ can be computed efficiently. Then every point of $\mathcal R$ is represented by
its unique preimage, and when $T$ is in bijection with a set of bit strings, a uniformly random point of $\mathcal R$
corresponds to a uniformly random string~\cite{Elligator,FF}. This is useful because points written in the usual
way are easy to recognize. For a curve $y^2=g(x)$, call $x\in\bbF_q$ a \emph{valid abscissa} if
$\chi(g(x))\ne-1$, that is, if there is a rational point with abscissa $x$. An observer can test whether a string
satisfies the curve equation, or whether its first coordinate is a valid abscissa. The preimage of a uniformly
random point of $\mathcal R$, by contrast, is a uniformly random string, which no such test can tell apart from random data.

\paragraph{Encodings by radicals.}
When $q\equiv2\pmod3$, the map $x\mapsto x^3$ is a bijection
of $\bbF_q$, and its inverse is a single exponentiation.
Boneh and Franklin~\cite{BF} used this observation to encode
into the elliptic curve $y^2=x^3+1$.
Kammerer, Lercier and Renault~\cite{PAIRING:KamLerRen10}
extended this idea to curves whose equations can be solved
by radicals. In genus two they obtained two families of
dimension two, one of which is given by
\[
    y^2=(x^3+3ax+2)^2+8bx^3,
\]
with encodings built from Cardano's formula and Icart's
encoding~\cite{C:Icart09}, and a bounded number of preimages
per point. They also gave an injective encoding to the
quasiquadratic curves $y^2=x^{2d}+x^d+a$, with explicit
inverse $t=y-x^d$. It requires $\gcd(d,q-1)=1$, so in
genus two $d=3$ and $q\equiv2\pmod3$, and these curves
then have exactly $q+1$ rational points.

Couveignes and Lercier~\cite{CouveignesLercier2014}
studied the geometry of parametrizations by radicals
and showed that, for sufficiently large odd
$q\equiv2\pmod3$, a positive proportion of genus-two
curves over $\bbF_q$ admit deterministic encodings.
% They also considered degree-three maps with a triple
% pole at a non-Weierstrass point, which play a central
% role in our construction.
They also considered degree-three maps with a triple
pole at a non-Weierstrass point, which we derive
independently from a family of plane curves in
the spirit of Icart.

\paragraph{Odd curves.} Fouque and Tibouchi~\cite{PAIRING:FouTib10} encode to odd curves $y^2=f(x)$ with
$f(-x)=-f(x)$ and $q\equiv3\pmod4$. Since $\chi(f(-t))=-\chi(f(t))$, exactly one of $\pm t$ is a
valid abscissa when $f(t)\ne0$, which gives an injective encoding on a set of representatives of $\{t,-t\}$. They also obtain an injective encoding into the
Jacobian by adding $g$ encoded points and excluding
pairs of conjugate points. In genus two, its image
covers about half of the Jacobian.
Odd curves form a family of dimension $g-1$, and
they always have the rational Weierstrass points
$(0,0)$ and $\infty$, so their Jacobians have
even order.

\paragraph{The Elligator~2 technique in higher genus.} Seck et al.~\cite{AFRICACRYPT:SBDK17} adapted
Elligator~2~\cite{Elligator} to three families of genus-two curves, and Seck and
Diarra~\cite{AFRICACRYPT:SecDia18} extended one of them to curves $y^2=x^{2g+1}+a_{2g-1}x^{2g-1}+\dots+a_0$ with
$g\le5$ and $q\equiv7\pmod8$, whose coefficients are fixed multiples of powers of one parameter. The encoding uses a
M\"obius involution $\rho$ with $\chi(f(\rho(v)))=-\chi(f(v))$, so exactly one of $v$ and $\rho(v)$ is a valid
abscissa, and the sign of $y$ records which. It is uniform $2{:}1$ and inverted by one square root, and in genus two
it gives hashing into the Jacobian~\cite{AFRICACRYPT:SBDK17}. 
\section{A Two-Branch Principle for Trigonal Maps}\label{sec:principle}
%======================================================================
Let $u:C\to\bbP^1$ be a morphism of degree $d\ge2$ over $\bbF_q$, and let $t\in\bbP^1(\bbF_q)$ be such that the
fibre $u^{-1}(t)$ is \emph{reduced}, that is, consists of $d$ distinct geometric points, and is cut out by a
squarefree $Q\in\bbF_q[X]$ of degree $d$, as for the functions used in this paper. Frobenius permutes the fibre by
$\pi_t=\pi_Q$, so by Stickelberger's theorem its rational points are the fixed points of $\pi_t$, and the character
of its discriminant is $\operatorname{sign}(\pi_t)$. The following fibre-character lemma shows that the sign controls the number of fixed points in the way we need only in degree three.

% Let $u:C\to\bbP^1$ be a morphism of degree $d\ge2$ defined over $\bbF_q$, and let $t\in\bbP^1(\bbF_q)$ be such that
% the fibre $u^{-1}(t)$ is reduced, that is, consists of $d$ distinct geometric points. Suppose that this fibre is
% cut out by a squarefree polynomial $Q\in\bbF_q[X]$ of degree $d$; this is the case for the functions used in this
% paper. Frobenius permutes the $d$ points of the fibre by the permutation $\pi_t=\pi_Q$ of
% Section~\ref{sec:prelim}. By Stickelberger's theorem, the rational points of the fibre are the fixed points of
% $\pi_t$, and the quadratic character of the fibre discriminant is the sign of $\pi_t$. The following
% fibre-character lemma shows that the sign controls the number of fixed points in the way we need only in degree
% three.
% \begin{lemma}\label{lem:fibre}
% Let $d\ge2$. Every odd permutation in $\fS_d$ has exactly one fixed point if and only if $d=3$, and for no
% $d\ge2$ does every even permutation have exactly one fixed point.
% \end{lemma}
\begin{lemma}\label{lem:fibre}
Let $d\ge2$ and $\varepsilon\in\{\pm1\}$. Every permutation $\pi\in\fS_d$ with $\operatorname{sign}(\pi)=\varepsilon$
has exactly one fixed point if and only if $d=3$ and $\varepsilon=-1$.
\end{lemma}
\begin{proof}
For $d=3$ and $\varepsilon=-1$, the odd permutations in $\fS_3$ are the three transpositions,
and each of them has exactly one fixed point. Now, suppose that every permutation of sign $\varepsilon$ in $\fS_d$ has exactly one fixed point. The
identity is even, so $\operatorname{sign}(\mathrm{id})=1$, and it fixes all $d\ge2$ letters; hence %$\varepsilon\ne1$, that is,
$\varepsilon=-1$. The transposition $(1\,2)$ is odd %, so it has sign $\varepsilon$,
and it fixes the $d-2$ letters
$3,\dots,d$. So, $d-2=1$, that is, $d=3$.
\hfill $\square$ \end{proof}
Combined with Stickelberger's theorem, the lemma gives the following criterion for fibres.

\begin{corollary}\label{cor:fibre}
Let $u:C\to\bbP^1$ be a morphism of degree $3$ defined over $\bbF_q$, and let $t\in\bbP^1(\bbF_q)$ be such that
the fibre $u^{-1}(t)$ is reduced and cut out by a squarefree cubic $Q$. If
$\chi(\Disc(Q))=-1$, then $u^{-1}(t)$ contains exactly one rational point.
\end{corollary}
\begin{proof}
By Stickelberger's theorem, $\chi(\Disc(Q))=\operatorname{sign}(\pi_t)$, where $\pi_t$ is the permutation of the fibre induced by
Frobenius, and the rational points of the fibre are the fixed points of $\pi_t$. If $\chi(\Disc(Q))=-1$, then
$\pi_t$ is odd, hence has exactly one fixed point by Lemma~\ref{lem:fibre}.
\hfill $\square$ \end{proof}

% {\blue \begin{lemma}\label{lem:fibre}
% Let $d\ge2$. There is a sign $\varepsilon\in\{\pm1\}$ such that every permutation in $\fS_d$ of sign $\varepsilon$
% has exactly one fixed point if and only if $d=3$, and then $\varepsilon=-1$. Consequently, for a morphism of degree
% $3$, a reduced fibre whose discriminant $\Delta$ satisfies $\chi(\Delta)=-1$ contains exactly one rational point,
% and for no other degree $d\ge2$ does a value of $\chi(\Delta)$ guarantee this.
% \end{lemma}
% \begin{proof}
% For $d=2$, the identity has two fixed points and the transposition none. For $d=3$, the odd elements of
% $\fS_3$ are the three transpositions, each with exactly one fixed point, while the even elements are the
% identity, with three fixed points, and the two $3$-cycles, with none; hence $\varepsilon=-1$ works and
% $\varepsilon=1$ does not. For $d\ge4$, a transposition is odd with $d-2\ge2$ fixed points and the identity is
% even with $d$ fixed points, so neither sign works. The consequence follows from Stickelberger's theorem.
% \hfill $\square$ \end{proof}}
By Corollary~\ref{cor:fibre}, for a morphism of degree three a single quadratic character can select a single
rational point, and this point determines its parameter through $u$. It remains to guarantee that a parameter with
the right character is always available, which we do by pairing the parameters with an involution.

\begin{definition}\label{def:validity}
Let $u:C\to\bbP^1$ have degree $3$, and let $B:\bbP^1(\bbF_q)\to\bbF_q$ be a function such that, for every
$t\in\bbP^1(\bbF_q)$ with $\chi(B(t))=-1$, the fibre $u^{-1}(t)$ contains exactly one rational point, denoted
$\mu(t)$. We call $B$ a \emph{selector} for $u$.
\end{definition}

With this notation, we can state the two-branch principle.

\begin{theorem}\label{thm:twobranch}
Let $u$ and $B$ be as in Definition~\ref{def:validity}, let $T\subseteq\bbP^1(\bbF_q)$, and let $\sigma:T\to T$ be
a fixed-point-free involution such that
\begin{equation}\label{eq:parity}
\chi\bigl(B(t)\bigr)\,\chi\bigl(B(\sigma(t))\bigr)=-1\qquad\text{for all }t\in T.
\end{equation}
For $t\in T$, let $t_0$ be the unique element of $\{t,\sigma(t)\}$ with $\chi(B(t_0))=-1$, and put $e(t)=\mu(t_0)$.
Then $e:T\to C(\bbF_q)$ is uniform $2{:}1$ onto its image, with $e^{-1}(e(t))=\{t,\sigma(t)\}$ and
$u(e(t))\in\{t,\sigma(t)\}$. Consequently, if $\cB\subseteq T$ contains exactly one element of each $\sigma$-orbit,
then $e|_{\cB}$ is injective, and its inverse on the image sends $R$ to the unique element of
$\cB\cap\{u(R),\sigma(u(R))\}$.
\end{theorem}
\begin{proof}
By~\eqref{eq:parity}, exactly one of $t$ and $\sigma(t)$ has $\chi(B)=-1$, so $e$ is well defined and
$e(\sigma(t))=e(t)$. Since $e(t)\in u^{-1}(t_0)$, we have $u(e(t))=t_0\in\{t,\sigma(t)\}$. If $e(t)=e(t')$, then
$u(e(t))$ lies in the orbits of both $t$ and $t'$, which are therefore equal.  The consequence for $e|_{\cB}$ is then straightforward.
\hfill $\square$ \end{proof}

Thus $u$ inverts $e$ up to $\sigma$, i.e. $e^{-1}(R)=\{u(R),\sigma(u(R))\}$ for every $R$ in the image of $e$. Since
$u$ is a function on $C$, each orbit $\cO$ outside $T$ may be assigned any rational point of $u^{-1}(\cO)$ without
losing injectivity, which makes exceptional inputs easy to handle. 
%Injectivity therefore depends only on $u$: a parameter orbit $\cO$ on which~\eqref{eq:parity} fails can be sent to any rational point $R$ with $u(R)\in\cO$, since $u(R)$ still identifies $\cO$. This makes exceptional inputs easy to handle.
Proposition~\ref{prop:geom} shows
that the encoding of Section~\ref{sec:genus2} is an instance of Theorem~\ref{thm:twobranch}.

% Thus $u$ inverts $e$ up to $\sigma$, i.e. $e^{-1}(R)=\{u(R),\sigma(u(R))\}$ for every $R$ in the image of $e$. Since
% $u$ is a function on $C$, any rational point of $u^{-1}(\{t,\sigma(t)\})$ may be assigned to the orbits outside
% $T$ without losing injectivity, which makes exceptional inputs easy to handle. Proposition~\ref{prop:geom} shows
% that the encoding of Section~\ref{sec:genus2} is an instance of Theorem~\ref{thm:twobranch}.

% Theorem~\ref{thm:twobranch} says that $u$ inverts $e$ up to $\sigma$: $e^{-1}(R)=\{u(R),\sigma(u(R))\}$ for every
% $R$ in the image of $e$. Injectivity therefore comes from $u$, which is a function on $C$, so a point determines
% the orbit of its parameter. In particular, any assignment of a rational point of $u^{-1}(\{t,\sigma(t)\})$ to the
% orbits outside $T$, where~\eqref{eq:parity} fails, keeps the encoding injective, which makes exceptional inputs
% easy to handle. Section~\ref{sec:genus2} constructs the encoding by explicit formulas, and
% Proposition~\ref{prop:geom} shows that it is an instance of the theorem.
%======================================================================
\section{Injective Encoding to Genus-Two Curves}\label{sec:genus2}
%======================================================================

Let $C:y^2=f(x)$ be a curve of genus two as in~\eqref{eq:curve}, with $\deg f\in\{5,6\}$ and $f_6=0$ if $\deg f=5$. As we already mentioned, we do
not need a rational Weierstrass point. Instead, we fix a rational point $P=(x_0,y_0)$ with $y_0\ne0$, and recall
that $\Pb=(x_0,-y_0)$. We first derive the encoding and check that it produces points of $C$, then give a formula
for its inverse, and finally explain the construction geometrically.

\subsection{Derivation of the encoding function}

As explained in the introduction, we follow Icart~\cite{C:Icart09} and intersect $C$ with a one-parameter family
of plane curves. For a cubic $A\in\bbF_q[X]$, to be chosen, and a parameter $t\in\bbF_q$, let
\[
\Gamma_t:\ y=t(x-x_0)^3-A(x-x_0).
\]
The points of $\Gamma_t$ have the form
\begin{equation}\label{eq:ansatz}
\bigl(x_0+r,\ tr^3-A(r)\bigr),\qquad r\in\bbF_q,
\end{equation}
and we look for those that lie on $C$. Substituting $y=tX^3-A(X)$, with $X=x-x_0$, into $y^2=f(x_0+X)$ gives the
equation
\[
\bigl(tX^3-A(X)\bigr)^2-f(x_0+X)=t^2X^6-2t\,X^3A(X)+\bigl(A(X)^2-f(x_0+X)\bigr)=0
\]
of degree at most $6$ in $X$. Its first two terms are divisible by $X^3$. If $A$ is chosen so that
\begin{equation}\label{eq:Acond}
A(X)^2\equiv f(x_0+X)\pmod{X^3},
\end{equation}
then the whole left-hand side is divisible by $X^3$; geometrically, every $\Gamma_t$ meets $C$ at
$\Pb=(x_0,-y_0)$ with multiplicity at least three. After removing the factor $X^3$ we are left with a cubic in
$X$, whose roots give the other intersection points. By Stickelberger's theorem, if the discriminant of this cubic is a non-square in $\bbF_q$, then it has exactly one root in $\bbF_q$. Consequently, the parameter $t$ uniquely determines a point of the form~\eqref{eq:ansatz}. Moreover, the point determines $t$, since $\Gamma_t$ depends linearly on $t$ and $y=tr^3-A(r)$ can be solved for $t$. This
is the whole idea of the construction; the rest of this subsection makes it precise.

\paragraph{The cubic $A$.} We now show that a cubic $A$ satisfying~\eqref{eq:Acond} exists, and give it
explicitly. Setting $X=0$ in~\eqref{eq:Acond} gives $A(0)^2=f(x_0)$, so $f(x_0)$ must be a square; this is why we
start from a rational point $P=(x_0,y_0)$ of $C$ and take $A(0)=y_0$. Since $f(x_0)=y_0^2$, the polynomial
\[
h(X)=f(x_0+X)-y_0^2
\]
vanishes at $X=0$, so $X$ divides $h$. We look for $\hat A$ of the form $y_0+\alpha h+\beta h^2$ with $\alpha,\beta\in\bbF_q$, and require that $\hat A^2$
agree with $f(x_0+X)=y_0^2+h$ up to terms divisible by $h^3$, and so by $X^3$.
Comparing the coefficients of $h$ and $h^2$ gives $2y_0\alpha=1$ and $\alpha^2+2y_0\beta=0$. Since $y_0\ne0$ and
$q$ is odd, these equations have the unique solution $\alpha=1/(2y_0)$ and $\beta=-1/(8y_0^3)$, that is,
\[
\hat A=y_0+\frac{h}{2y_0}-\frac{h^2}{8y_0^3}\in\bbF_q[X].
\]
Expanding the square and using $f(x_0+X)=y_0^2+h$, the terms of degree at most two in $h$ cancel, and we obtain the
identity
\[
\hat A^2-f(x_0+X)=\frac{h^3\,(h-8y_0^2)}{64\,y_0^6}.
\]
The right-hand side is divisible by $h^3$, hence by $X^3$, so $\hat A$ satisfies~\eqref{eq:Acond}. Only the
remainder of $\hat A$ modulo $X^3$ matters: we call it $A_0$, a polynomial of degree at most $2$ with $A_0(0)=y_0$.
Adding a multiple of $X^3$ does not affect~\eqref{eq:Acond}, so for a parameter $a_3\in\bbF_q$ we put
\begin{equation}\label{eq:AC}
A(X)=A_0(X)+a_3X^3,\qquad C_P(X)=\frac{A(X)^2-f(x_0+X)}{X^3}.
\end{equation}
Then $C_P$ is a polynomial of degree at most $3$, and its $X^3$-coefficient is the $X^6$-coefficient of
$A^2-f(x_0+X)$, namely $a_3^2-f_6$. 
% Explicitly, $A_0=y_0+y_1X+y_2X^2$ with $y_1=f_1/(2y_0)$ and $y_2=(f_2/2-y_1^2)/(2y_0)$, where $f_1=f'(x_0)$ and $f_2=f''(x_0)$.

\paragraph{The cubic $Q_t$ and its discriminant.} For $t\in\bbF_q$ we define
\begin{equation}\label{eq:Qt}
Q_t(X)=t^2X^3-2t\,A(X)+C_P(X)\in\bbF_q[X],\qquad B(t)=\Disc_X\bigl(Q_t\bigr)\in\bbF_q[t],
\end{equation}
where $B$ is computed with~\eqref{eq:disc}, the leading coefficient included even when it vanishes. By the
derivation above,
\begin{equation}\label{eq:key}
\bigl(tX^3-A(X)\bigr)^2-f(x_0+X)=X^3\,Q_t(X).
\end{equation}
The $X^3$-coefficient of $Q_t$ is $t^2-2ta_3+a_3^2-f_6=(t-a_3)^2-f_6$. In~\eqref{eq:disc} the leading coefficient
has degree $2$ in $t$ and the others degree at most $1$, so $\deg B\le6$.

Having constructed $Q_t$ and its discriminant $B$, we now use them to attach a rational point to each parameter.
By~\eqref{eq:key}, every root of $Q_t$ gives a point of $C$. The next lemma records this and counts the rational
roots. %; part~(iii) is the step that uses Stickelberger's theorem.

\begin{lemma}\label{lem:fibres}
Let $t\in\bbF_q$.
\begin{enumerate}[label=(\roman*)]
\item For every root $r\in\bbF_q$ of $Q_t$, the point $R_t(r)=\bigl(x_0+r,\ tr^3-A(r)\bigr)$ lies in $C(\bbF_q)$,
and $R_t(r)\ne P$. Distinct roots give distinct points.
\item If $(t-a_3)^2=f_6$, then $w=t-a_3$ lies in $\bbF_q$, and $\infty_w$ is a rational point.
\item If $\chi(B(t))=-1$ and $(t-a_3)^2\ne f_6$, then $Q_t$ has exactly one root $r_t\in\bbF_q$. If
$\chi(B(t))=-1$ and $(t-a_3)^2=f_6$, then $Q_t$ has no root in $\bbF_q$.
\item If $B(t)=0$ and $(t-a_3)^2\ne f_6$, then all roots of $Q_t$ lie in $\bbF_q$.
\end{enumerate}
\end{lemma}
\begin{proof}
\begin{enumerate}[label=(\roman*)]
\item  Substituting $X=r$ into~\eqref{eq:key} gives $(tr^3-A(r))^2=f(x_0+r)$, so $R_t(r)\in C(\bbF_q)$. Distinct roots $r$ give distinct abscissas $x_0+r$, hence distinct points. If $r\ne0$, the abscissa of $R_t(r)$ differs
from $x_0$, so $R_t(r)\ne P$. If $r=0$, then $R_t(0)=(x_0,-A(0))=(x_0,-y_0)=\Pb\ne P$, since $y_0\ne0$.
\item Put $w=t-a_3\in\bbF_q$. If $\deg f=5$, then $w=0$ and $\infty_w=\infty$. If $\deg f=6$, then $f_6=w^2$ is a square,
so both points at infinity, including $\infty_w$, are rational.
\item If $(t-a_3)^2\ne f_6$, then $Q_t$ is a separable cubic with $\chi(\Disc(Q_t))=-1$, so it has exactly one root
in $\bbF_q$ by Stickelberger's theorem. If $(t-a_3)^2=f_6$, then $Q_t=bX^2+cX+d$ and $B(t)=b^2(c^2-4bd)$; now
$\chi(B(t))=-1$ forces $b\ne0$ and $c^2-4bd$ to be a non-square, so $Q_t$ has no root in $\bbF_q$.
\item $Q_t$ is a cubic over $\bbF_q$ with a repeated root. Frobenius preserves multiplicities, so the repeated
root and the remaining root both lie in $\bbF_q$.
\end{enumerate}
\hfill $\square$ \end{proof}
Lemma~\ref{lem:fibres} lets us attach a rational point to every parameter $t$ with $\chi(B(t))=-1$, and to every
root of $B$:
\begin{enumerate}
\item if $\chi(B(t))=-1$, let
\[
\mu(t)=\begin{cases}R_t(r_t)&\text{if }(t-a_3)^2\ne f_6,\\ \infty_{t-a_3}&\text{otherwise;}\end{cases}
\]
\item if $B(t)=0$, let
\[
\kappa(t)=\begin{cases}\infty_{t-a_3}&\text{if }(t-a_3)^2=f_6,\\ R_t(r)&\text{otherwise,}\end{cases}
\]
where $r$ is the simple root of $Q_t$ if $Q_t$ has a double root, and its triple root otherwise.
\end{enumerate}

\subsection{The inverse and the parity condition}

Conversely, each point $R_t(r)=\bigl(x_0+r,\ tr^3-A(r)\bigr)$ determines its parameter. If $r\ne0$, we solve $y=tr^3-A(r)$ for $t$, and if
$r=0$, the equation $Q_t(0)=0$ determines $t$. This gives the following map from $C(\bbF_q)$ to $\bbP^1(\bbF_q)$,
which inverts the encoding on its image. For $R\in C(\bbF_q)$ we put
\begin{equation}\label{eq:uP}
u_P(R)=\begin{cases}
\dfrac{A(x-x_0)+y}{(x-x_0)^3}&\text{if }R=(x,y)\text{ with }x\ne x_0,\\[1.5ex]
\dfrac{C_P(0)}{2y_0}&\text{if }R=\Pb,\\[1.5ex]
\infty&\text{if }R=P,\\[0.5ex]
a_3+w&\text{if }R=\infty_w.
\end{cases}
\end{equation}

\begin{lemma}\label{lem:inverse}
Let $t\in\bbF_q$. Then $u_P(R_t(r))=t$ for every root $r\in\bbF_q$ of $Q_t$, and $u_P(\infty_{t-a_3})=t$ whenever
$(t-a_3)^2=f_6$. In particular, $u_P(\mu(t))=t$ and $u_P(\kappa(t))=t$ whenever these points are defined.
\end{lemma}
\begin{proof}
Let $R_t(r)=(x,y)$, so that $x-x_0=r$ and $y=tr^3-A(r)$. If $r\ne0$, then $(A(r)+y)/r^3=t$. If $r=0$, then
$R_t(r)=\Pb$ by Lemma~\ref{lem:fibres}(i), and $Q_t(0)=C_P(0)-2ty_0=0$ gives $t=C_P(0)/(2y_0)$. The statement for
$\infty_{t-a_3}$ is the definition of $u_P$ at infinity.
\hfill $\square$ \end{proof}

By Lemma~\ref{lem:inverse}, $u_P$ recovers the parameter of every point we select, so the encoding is injective
wherever it is defined. It remains to make it defined everywhere. A parameter $t$ yields a point only when
$\chi(B(t))=-1$, so the two-branch principle needs an involution along which the character of $B$ changes sign.
We obtain it from a symmetry of $B$.

\begin{definition}\label{def:admissible}
A triple $(P,a_3,D)$ with $P\in C(\bbF_q)$ not a Weierstrass point, $a_3\in\bbF_q$ and $D\in\bbF_q^*$ a non-square
is \emph{admissible} if $B\ne0$ and
\begin{equation}\label{eq:Pi}
t^6\,B(D/t)=D^3\,B(t)\qquad\text{in }\bbF_q[t].
\end{equation}
Writing $B(t)=\beta_0+\beta_1t+\dots+\beta_6t^6$, condition~\eqref{eq:Pi} is equivalent to the three equations
\begin{equation}\label{eq:Pi3}
\beta_0=D^3\beta_6,\qquad \beta_1=D^2\beta_5,\qquad \beta_2=D\beta_4 .
\end{equation}
We call $P$ an \emph{admissible point} if $(P,a_3,D)$ is admissible for some $a_3$ and $D$.
\end{definition}
In other words, $B$ is invariant under $t\mapsto D/t$ up to the factor $D^3$. This factor is forced: since
$\deg B=6$, comparing coefficients in $t^6B(D/t)=c\,B(t)$ gives $c=\pm D^3$, and we take $c=D^3$ because it is a
non-square. The next lemma shows that this gives the parity condition~\eqref{eq:parity} required by the two-branch
principle.

\begin{lemma}\label{lem:parity}
Let $(P,a_3,D)$ be admissible. For every $t\in\bbF_q^*$, $B(t)=0$ if and only if $B(D/t)=0$, and otherwise
\[
\chi\bigl(B(t)\bigr)\,\chi\bigl(B(D/t)\bigr)=\chi(D)=-1 .
\]
\end{lemma}
\begin{proof}
By~\eqref{eq:Pi}, $B(D/t)=D^3B(t)/t^6$, so $B(t)B(D/t)=D^3B(t)^2/t^6$ has character $\chi(D)$.
\hfill $\square$ \end{proof}

The same holds for the pair $\{0,\infty\}$ if we put $B(\infty)=\beta_6$, since $\beta_0=D^3\beta_6$.
The normalization $\sigma(t)=D/t$ entails no loss of generality, as the following remark shows.

\begin{remark}\label{rem:normal}
An involution of $\bbP^1$ over $\bbF_q$ without a rational fixed point does not fix $\infty$, so it has the form
$t\mapsto \omega+D'/(t-\omega)$ with $\omega\in\bbF_q$ and $D'\in\bbF_q^*$. Its fixed points satisfy $(t-\omega)^2=D'$, so $D'$ is a
non-square. Replacing $a_3$ by $a_3-\omega$ replaces $A$ by $A-\omega X^3$. Since $tX^3-(A-\omega X^3)=(t+\omega)X^3-A$, this replaces
$Q_t$ by $Q_{t+\omega}$ and $B(t)$ by $B(t+\omega)$, which turns the involution into $t\mapsto D'/t$. So,
condition~\eqref{eq:Pi}, with $a_3$ and the non-square $D$ free, covers every involution without a rational fixed
point.
\end{remark}

\subsection{The encoding}

Let $(P,a_3,D)$ be admissible. The involution $\sigma(t)=D/t$ splits $\bbP^1(\bbF_q)$ into the orbit
$\{0,\infty\}$ and the $(q-1)/2$ orbits $\{t,D/t\}$ with $t\in\bbF_q^*$, each of which contains exactly one
non-zero square. For $t\in\bbP^1(\bbF_q)$ we write $\cO_t=\{t,\sigma(t)\}$ for the orbit of $t$; thus
$\cO_0=\{0,\infty\}$. For each orbit $\cO$ we define a rational point $e(\cO)$ as follows.
\begin{itemize}[leftmargin=*]
\item If $\cO=\cO_0$, then $e(\cO)=\mu(0)$ if $\chi(B(0))=-1$, % (here $Q_0=C_P$), 
and $e(\cO)=P$ otherwise.
\item If $\cO=\cO_t$ with $t\in\bbF_q^*$ and $B(t)\ne0$, then $e(\cO)=\mu(t_0)$, where $t_0\in\cO$ is the element with
$\chi(B(t_0))=-1$.
\item If $\cO=\cO_t$ with $t\in\bbF_q^*$, $B(t)=0$ and $t$ the square in $\cO$, then $e(\cO)=\kappa(t)$.
\end{itemize}
These points are well defined by Lemmas~\ref{lem:fibres} and~\ref{lem:parity}. We can now state the main result.

\begin{theorem}\label{thm:main}
Let $(P,a_3,D)$ be admissible. The map
\[
\iota_P:\Sstar\longrightarrow C(\bbF_q),\qquad \iota_P(m)=e\bigl(\cO_{\inj(m)^2}\bigr)
\]
is an injective encoding with exactly $(q+1)/2$ image points. Its inverse on the image is
$R\mapsto|\inj^{-1}(\sqrt{t})|$, where $t$ is the square in $\cO_{u_P(R)}$, with $t=0$ if $\cO_{u_P(R)}=\cO_0$.
\end{theorem}
\begin{proof}
The map $m\mapsto\inj(m)^2$ is a bijection from $\Sstar$ onto $\{0\}\cup(\bbF_q^*)^2$, which contains exactly one
element of each of the $(q+1)/2$ orbits of $\sigma$. By Lemma~\ref{lem:inverse} and $u_P(P)=\infty$, every point
$e(\cO)$ satisfies
$u_P\bigl(e(\cO)\bigr)\in\cO.$ If $e(\cO)=e(\cO')$, then $u_P(e(\cO))$ lies in both $\cO$ and $\cO'$, so $\cO=\cO'$, since distinct orbits are disjoint. Hence
$e$ is injective on orbits, so $\iota_P$ is injective and its image has exactly $(q+1)/2$ points. For $R=e(\cO)$, the
orbit $\cO$ is $\cO_{u_P(R)}$, and its square representative $t$ gives $m=|\inj^{-1}(\sqrt t)|$; this is the stated
inverse.
\hfill $\square$ \end{proof}
Since $|C(\bbF_q)|=q+1+O(\sqrt q)$, the image contains about half of the rational points.
Every orbit of $\sigma$ yields a point: the at most three orbits on which $B$ vanishes are handled by $\kappa$, and
the orbit $\{0,\infty\}$ by the point $P$.

We now turn Theorem~\ref{thm:main} into explicit procedures. Algorithm~\ref{alg:encode} computes $\iota_P$ and
its inverse, following the case distinction in the definition of $e$, and the decoder recovers the parameter with
$u_P$. To simplify the formulas, we translate $x$ so that $x_0=0$; then $P=(0,y_0)$ and $u_P=(A(x)+y)/x^3$.

\begin{algorithm}[htbp]
\caption{Trigonal two-branch injective encoding and inversion on $\Sstar$, $q$ odd}
\label{alg:encode}
\begin{algorithmic}[1]
\Statex \textbf{Data:} $f$ of degree $5$ or $6$; an admissible triple $(P,a_3,D)$ with $x_0=0$, so that
$P=(0,y_0)$; the polynomials $A$, $C_P$ and $B$ of~\eqref{eq:AC} and~\eqref{eq:Qt}.
\Statex
\Statex \textbf{Encode}$(m)$:
\Require $m\in\Sstar=\{0,1,\dots,\frac{q-1}{2}\}$
\Ensure the image of $m$ in $C(\bbF_q)$
\State $t\gets\inj(m)^2$ \Comment{square representative of $\cO_t$}
\If{$t=0$} \Comment{orbit $\cO_0=\{0,\infty\}$}
  \If{$\chi(B(0))=-1$} $t_0\gets0$
  \Else\ \Return $P$ \Comment{$u_P^{-1}(\infty)=\{P\}$}
  \EndIf
\ElsIf{$B(t)=0$} \Return $\kappa(t)$
       \Comment{at most three orbits}
\ElsIf{$\chi(B(t))=-1$} $t_0\gets t$ \Comment{$t_0\in \cO_t=\{t,D/t\}$}
\Else\ $t_0\gets D/t$
       \Comment{$\chi(B(D/t))=-1$ by Lemma~\ref{lem:parity}}
\EndIf
\If{$(t_0-a_3)^2=f_6$} \Return $\infty_{t_0-a_3}$ \Comment{a point at infinity}
\EndIf
\State $x\gets$ the unique root in $\bbF_q$ of $Q_{t_0}(X)=t_0^2X^3-2t_0A(X)+C_P(X)$
\State \Return $\bigl(x,\ t_0x^3-A(x)\bigr)$
\end{algorithmic}

\vspace{0.5em}
\hrule
\vspace{0.5em}

\begin{algorithmic}[1]
\Statex \textbf{Decode}$(R)$:
\Require $R\in C(\bbF_q)$
\Ensure $m\in\Sstar$ with $\textsc{Encode}(m)=R$, or $\bot$
\If{$R=P$}
  \State $t\gets0$ \Comment{$u_P(P)=\infty\in \cO_0$}
\ElsIf{$R=\infty_w$}
  \State $t\gets a_3+w$
\ElsIf{$x(R)=0$}
  \State $t\gets C_P(0)/\bigl(A(0)-y(R)\bigr)$ \Comment{$R=\Pb$}
\Else
  \State $t\gets\bigl(A(x(R))+y(R)\bigr)/x(R)^3$ \Comment{$t=u_P(R)$}
\EndIf
\If{$t\ne0$ and $\chi(t)=-1$}
  \State $t\gets D/t$ \Comment{square representative of $\cO_t$}
\EndIf
\State $m\gets\bigl|\inj^{-1}(\sqrt{t})\bigr|$
\If{$\textsc{Encode}(m)=R$} \Return $m$ \Comment{image membership check}
\Else\ \Return $\bot$
\EndIf
\end{algorithmic}
\end{algorithm}

\paragraph{Cost.} Encoding evaluates $B(t)$ with six multiplications and computes one quadratic character; by
Lemma~\ref{lem:parity}, no second character is needed. It then finds the unique root $r$ of $Q_{t_0}$ in $\bbF_q$
as $\gcd(Q_{t_0},X^q-X)=X-r$, which takes one exponentiation modulo $Q_{t_0}$ and no randomness; for $p>3$,
Cardano's formula is an alternative. Decoding costs one inversion, one character and one square root, plus one
encoding to check that the point lies in the image.

% \paragraph{Cost.} Encoding evaluates $B$ at $t$, which takes six multiplications in the nested form
% $B(t)=\beta_0+t(\beta_1+t(\beta_2+\dots+t\beta_6))$, and computes the single character $\chi(B(t))$; by
% Lemma~\ref{lem:parity}, the character of $B(D/t)$ is then known. The coefficients of $Q_{t_0}$ cost a few more
% multiplications. It remains to find the unique root $r$ of $Q_{t_0}$ in $\bbF_q$. The other two roots do not lie in
% $\bbF_q$, so $\gcd(Q_{t_0},X^q-X)=X-r$. We compute $X^q\bmod Q_{t_0}$ by one exponentiation, about $\log_2q$
% squarings of polynomials of degree at most two, and then this gcd; no randomness is needed. For $p>3$, Cardano's
% formula, with one square root and one cube root in $\bbF_{q^2}$, is an alternative. Decoding costs one inversion,
% one character and one square root, plus one encoding to check that the point lies in the image.

\subsection{Admissible points}\label{sec:admissible}
Throughout, we assume that an admissible triple $(P,a_3,D)$ is given; it is a public parameter of the curve,
computed once. Not every curve of genus two has an admissible point: the points $P$ form a curve, and by
Remark~\ref{rem:normal} the parity condition asks for an involution of $\bbP^1$ that preserves the six roots of $B$,
which is one algebraic condition. We therefore expect finitely many admissible points over
$\overline{\bbF}_q$, each rational with positive probability, and state this as a conjecture.

\begin{conjecture}\label{conj}
There is $c>0$ such that, for all sufficiently large odd $q$, a proportion at least $c$ of genus-two curves over
$\bbF_q$ have an admissible point.
\end{conjecture}

We now show that admissible points of a given curve are easy to find, and that curves with an admissible point
are easy to construct.

\paragraph{Finding admissible points.} Condition~\eqref{eq:Pi3},
\[
\beta_0=D^3\beta_6,\qquad \beta_1=D^2\beta_5,\qquad \beta_2=D\beta_4,
\]
is a system of three polynomial equations in $x_0$, $y_0$, $a_3$ and $D$, with $y_0^2=f(x_0)$. We first eliminate $y_0$. After scaling by $\nu=8y_0f(x_0)$, the
coefficients $\beta_i$ of $B$ become polynomials in $x_0$ and $\nu a_3$ alone. The third equation
of~\eqref{eq:Pi3} gives $D=\beta_2/\beta_4$. Substituting it into the other two gives
\[
\beta_1\beta_4^2=\beta_2^2\beta_5,\qquad \beta_0\beta_4^3=\beta_2^3\beta_6 .
\]
These are two equations in the two unknowns $x_0$ and $\nu a_3$, so it remains to eliminate $\nu a_3$. Their resultant in $\nu a_3$ is a single polynomial in $x_0$. Using the AI assistant Claude (Anthropic), we computed it for random curves over $\bbF_{2^{31}-1}$. For a generic quintic it has degree $1665$, and for a generic sextic degree $1818$. In both cases it is divisible by $f(x_0)^{153}$, which belongs to the excluded points with $y_0=0$, and the remaining factor, which we denote by $H(x_0)$, has degree $900$. %{\blue These are the degrees of the generic resultant over $\mathbb Z[f_0,\dots,f_6]$, hence they hold for all curves outside a proper closed subset and in all but finitely many characteristics.}
Appendix~\ref{app:admissible} gives the details.

The abscissas of all admissible points are among the roots of $H$ in $\bbF_q$. Finding these roots takes
time polynomial in $\log q$. For each root $x_0$, we recover $a_3$ and $D$, and keep the root if $D$ is a
non-square. If $f(x_0)$ is a square, this gives an admissible point of $C$; otherwise the root belongs to the quadratic
twist of $C$ and is discarded, since the elimination does not see the sign of $f(x_0)$.

\paragraph{Constructing curves.} Conversely, we can choose the point first and the curve afterwards. Take $x_0=0$,
some $y_0\ne0$, a cubic $A$ with $A(0)=y_0$ and $X^3$-coefficient $a_3$, and a non-square $D$. For unknowns
$k_0,k_1,k_2$, put
\[
f=A^2-x^3\bigl(k_0+k_1x+k_2x^2+k_3x^3\bigr),
\]
with $k_3=a_3^2$ for a quintic and any $k_3\ne a_3^2$ for a sextic. Then $P=(0,y_0)$ lies on $C$,
condition $A(X)^2\equiv f(x_0+X)\pmod{X^3}$ holds by construction, and $C_P=k_0+k_1X+k_2X^2+k_3X^3$. Condition~\eqref{eq:Pi3} now
becomes three polynomial equations in $k_0,k_1,k_2$, of total degrees $4$, $3$ and $3$. They have at most $36$
isolated solutions, which we again find with resultants (Appendix~\ref{app:admissible}). Every solution for which
$f$ is squarefree gives a curve of genus two with the admissible triple $(P,a_3,D)$.

\subsection{Geometric interpretation}
The encoding and its inverse were derived from the family $\Gamma_t$. We now explain
the geometry behind them: $u_P$ is a function of degree three on $C$, and Theorem~\ref{thm:main} is the two-branch
principle of Theorem~\ref{thm:twobranch} applied to it. Put $s=x-x_0$, a function on $C$ that vanishes to order $1$
at $P$ and at $\Pb$ and nowhere else on the affine part of $C$.

\begin{proposition}\label{prop:geom}
The map~\eqref{eq:uP} is the function
\[
u_P=\frac{A(s)+y}{s^3}=\frac{C_P(s)}{A(s)-y}
\]
on $C$. It has a pole of order $3$ at $P$ and no other pole, so $u_P:C\to\bbP^1$ has degree $3$ and is totally
ramified at $P$. For $t\in\bbF_q$, the fibre $u_P^{-1}(t)$ consists of the points $R_t(r)$ for the roots
$r\in\overline{\bbF}_q$ of $Q_t$, together with $\infty_{t-a_3}$ if $(t-a_3)^2=f_6$. Consequently, $B$ is a selector
for $u_P$ in the sense of Definition~\ref{def:validity}, and $\mu(t)$ is the unique rational point of the fibre
$u_P^{-1}(t)$ when $\chi(B(t))=-1$.
\end{proposition}
\begin{proof}
The two expressions agree on $C$ because $(A(s)+y)(A(s)-y)=A(s)^2-f(x_0+s)=C_P(s)s^3$. On the affine part, a pole
can only occur where $s=0$, that is, at $P$ or $\Pb$. At $P$, the numerator $A(s)+y$ takes the value $2y_0\ne0$ and
$s^3$ vanishes to order $3$, so $u_P$ has a pole of order exactly $3$. At $\Pb$, the denominator $A(s)-y$ of the
second expression takes the value $2y_0\ne0$, so $u_P$ is regular there, with value $C_P(0)/(2y_0)$. At infinity,
write
\[
u_P=a_3+\frac{A_0(s)}{s^3}+\frac{y}{x^3}\Bigl(\frac{x}{s}\Bigr)^{3}.
\]
The function $1/x$ vanishes at every point at infinity. Since $A_0$ has degree at most $2$, the function
$A_0(s)/s^3$ is a polynomial in $1/x$ without constant term divided by $(1-x_0/x)^3$, so it takes the value $0$
there; likewise $x/s=1/(1-x_0/x)$ takes the value $1$. Since $y/x^3$ takes the value $w$ at $\infty_w$, we obtain
$u_P(\infty_w)=a_3+w$. Thus the function agrees with~\eqref{eq:uP} at every point.

For the fibre, let $R=(x_0+r,y)$ be an affine point with $u_P(R)=t$; then $R\ne P$. If $r\ne0$, then
$y=tr^3-A(r)$, and~\eqref{eq:key} shows that $Q_t(r)=0$. If $r=0$, then $R=\Pb$ and $t=C_P(0)/(2y_0)$, so
$Q_t(0)=0$. Together with Lemma~\ref{lem:inverse}, this shows that the affine points of the fibre are exactly the
points $R_t(r)$; the points at infinity in the fibre are those with $a_3+w=t$. The last statement follows from
Lemma~\ref{lem:fibres}(iii), since $r\mapsto R_t(r)$ is injective and defined over $\bbF_q$, and the other point at
infinity, if any, has $u_P$-value $a_3-(t-a_3)\ne t$.
\hfill $\square$ \end{proof}

By Riemann--Roch, $\dim L(3P)=2$, so every non-constant function whose only pole is a pole of order at most $3$ at
$P$ has the form $\alpha u_P+\beta$ with $\alpha\ne0$; changing $a_3$ only translates $u_P$. The fibre over $\infty$
is the single rational point $P$, which is why $P$ is the natural image of the orbit $\{0,\infty\}$.

%======================================================================
\section{Encoding to the Jacobian}\label{sec:jac}
%======================================================================

Cryptography in genus two uses the group $\Jac(C)(\bbF_q)$ rather than the set $C(\bbF_q)$. In this section we
turn the injective encoding $\iota_P$ into an injective encoding of pairs of field elements into the Jacobian
whose image is about one eighth of $\Jac(C)(\bbF_q)$, together with an efficient inverse.

\paragraph{Divisors of degree two.} Let $D_\infty$ be the divisor of poles of the abscissa $x$, that is,
$D_\infty=2\infty$ on an imaginary model and $D_\infty=\infty_w+\infty_{-w}$ with $w^2=f_6$ otherwise. It is
rational, and the effective divisors linearly equivalent to it are exactly the fibres $R+\overline R$ of $x$. %, where $\overline R$ denotes the image of $R$ under the hyperelliptic involution.
We use two standard facts on curves of
genus two~\cite{Avanzi}. First, $E\mapsto[E-D_\infty]$ identifies classes of rational divisors of degree two with
$\Jac(C)(\bbF_q)$. Second, by Riemann--Roch, every divisor class of degree two contains an effective divisor, and
this effective divisor is unique unless the class is that of $D_\infty$. Since a unique effective divisor in a
rational class is fixed by Frobenius, it is rational.

\paragraph{The encoding.}
Let $(P,a_3,D)$ be admissible, and put $n=(q+1)/2=|\Sstar|$. Following Fouque and Tibouchi~\cite{PAIRING:FouTib10}, we extend our encoding to the Jacobian by adding two encoded points. Since $\Jac(C)(\bbF_q)$ has about $q^2$ elements,
whereas $C(\bbF_q)$ has only about $q$ points, this allows us to reach a positive proportion of the Jacobian. To a pair of messages $(m_1,m_2)$ we associate the class
of $$\iota_P(m_1)+\iota_P(m_2)-D_\infty.$$
Two restrictions are needed for this to be injective. First, the sum does not
depend on the order of $m_1$ and $m_2$, so we take unordered pairs, written with $m_1\le m_2$ as integers in
$\Sstar$. Second, a point and its conjugate add up to zero: for every $R\in C(\bbF_q)$ the divisor
$R+\overline R-D_\infty$ is principal, so all pairs with
$\iota_P(m_2)=\overline{\iota_P(m_1)}$ map to the zero class, and we exclude them. We therefore put
\[
\cN=\bigl\{(m_1,m_2)\in\Sstar\times\Sstar:\ m_1\le m_2,\ \iota_P(m_2)\ne\overline{\iota_P(m_1)}\bigr\}
\]
and define
\[
J_P:\cN\longrightarrow\Jac(C)(\bbF_q),\qquad J_P(m_1,m_2)=\bigl[\iota_P(m_1)+\iota_P(m_2)-D_\infty\bigr].
\]
Few pairs are lost. Since $\iota_P$ is injective, each $m\in\Sstar$ has at most one partner $m'$ with
$\iota_P(m')=\overline{\iota_P(m)}$, so at most $n$ pairs are excluded and $|\cN|\ge n(n+1)/2-n=n(n-1)/2$.
The set $\cN$ is never computed: membership of a given pair is decided during encoding by comparing
$\iota_P(m_2)$ with $\overline{\iota_P(m_1)}$. A uniformly random pair lies outside $\cN$ with probability at most
about $4/q$, and such a pair is rejected.

\begin{proposition}\label{prop:jac}
The map $J_P$ is injective, and its image contains at least $n(n-1)/2=(q^2-1)/8$ elements. Its inverse on the image sends a class $\mathfrak D$ to the pair $(m_1,m_2)$ obtained as follows:
compute the effective divisor $E$ in the class $\mathfrak D+[D_\infty]$, write $E=R_1+R_2$ with $R_1,R_2\in C(\bbF_q)$,
decode $R_1$ and $R_2$ with Algorithm~\ref{alg:encode}, and order the results.
\end{proposition}
\begin{proof}
For $(m_1,m_2)\in\cN$ put $R_i=\iota_P(m_i)$ and $E=R_1+R_2$. Since $R_2\ne\overline{R_1}$, the divisor $E$ is not a
fibre of $x$, so $E\not\sim D_\infty$, and by the second fact $E$ is the only effective divisor in its class. Hence
$J_P(m_1,m_2)=J_P(m_1',m_2')$ implies $\{R_1,R_2\}=\{\iota_P(m_1'),\iota_P(m_2')\}$. Since $\iota_P$ is injective
and both pairs are ordered by $m_1\le m_2$, we get $(m_1,m_2)=(m_1',m_2')$. The same argument shows that the
procedure in the statement inverts $J_P$, and the bound on the image is the bound on $|\cN|$ above.
\hfill $\square$ \end{proof}

Algorithm~\ref{alg:jac} makes Proposition~\ref{prop:jac} explicit for an imaginary model,
using the Mumford representation $(U,V)$ of classes~\cite{Cantor87}. Encoding interpolates the two points, and
decoding recovers them with one quadratic character and one square root, so both cost about twice as much as for a
single point.
% \paragraph{Computation.} Algorithm~\ref{alg:jac} makes Proposition~\ref{prop:jac} explicit for an imaginary model,
% where $D_\infty=2\infty$ and classes are given by their Mumford representation $(U,V)$~\cite{Cantor87}: $U$ is
% monic of degree at most two, $\deg V<\deg U$, $U$ divides $f-V^2$, and the effective divisor $E$ consists of the
% points $(\xi,V(\xi))$ for the roots $\xi$ of $U$, completed by $\infty$ when $\deg U<2$. Encoding writes down the
% line through the two points (the tangent if they coincide), and decoding recovers the two points with one quadratic
% character and one square root. Both therefore cost about twice as much as for a single point.

\begin{algorithm}[h]
\caption{Injective encoding to the Jacobian and its inverse, imaginary model}
\label{alg:jac}
\begin{algorithmic}[1]
\Statex \textbf{Data:} $f$ of degree $5$; an admissible triple $(P,a_3,D)$; Algorithm~\ref{alg:encode}.
\Statex
\Statex \textbf{EncodeJac}$(m_1,m_2)$:
\Require $m_1,m_2\in\Sstar$ with $m_1\le m_2$
\Ensure the Mumford representation $(U,V)$ of $J_P(m_1,m_2)$, or $\bot$ if $(m_1,m_2)\notin\cN$
\State $R_1\gets\textsc{Encode}(m_1)$, \ $R_2\gets\textsc{Encode}(m_2)$
\If{$R_2=\overline{R_1}$} \Return $\bot$ \Comment{includes $R_1=R_2$ a Weierstrass point}
\EndIf
\If{$R_2=\infty$} \textbf{swap} $R_1,R_2$ \EndIf
\If{$R_1=\infty$}
  \State \Return $\bigl(X-x(R_2),\ y(R_2)\bigr)$ \Comment{$E=\infty+R_2$}
\EndIf
\State $(x_1,y_1)\gets R_1$, \ $(x_2,y_2)\gets R_2$
\If{$x_1\ne x_2$}
  \State $\lambda\gets(y_2-y_1)/(x_2-x_1)$ \Comment{chord}
\Else
  \State $\lambda\gets f'(x_1)/(2y_1)$ \Comment{$R_1=R_2$, $y_1\ne0$: tangent}
\EndIf
\State \Return $\bigl((X-x_1)(X-x_2),\ y_1+\lambda(X-x_1)\bigr)$
\end{algorithmic}

\vspace{0.5em}
\hrule
\vspace{0.5em}

\begin{algorithmic}[1]
\Statex \textbf{DecodeJac}$(U,V)$:
\Require the Mumford representation $(U,V)$ of a class in $\Jac(C)(\bbF_q)$
\Ensure $(m_1,m_2)\in\cN$ with $\textsc{EncodeJac}(m_1,m_2)=(U,V)$, or $\bot$
\If{$\deg U=0$} \Return $\bot$ \Comment{zero class, not in the image}
\ElsIf{$\deg U=1$}
  \State $R_1\gets\infty$, \ $R_2\gets(\xi,V(\xi))$ with $U=X-\xi$
\Else
  \State write $U=X^2+u_1X+u_0$ and put $\delta\gets u_1^2-4u_0$
  \If{$\delta\ne0$ and $\chi(\delta)=-1$} \Return $\bot$ \Comment{$R_1,R_2$ not rational}
  \EndIf
  \State $\xi_{1,2}\gets(-u_1\pm\sqrt\delta)/2$, \ $R_i\gets(\xi_i,V(\xi_i))$ for $i=1,2$
\EndIf
\State $m_1\gets\textsc{Decode}(R_1)$, \ $m_2\gets\textsc{Decode}(R_2)$
\If{$m_1=\bot$ or $m_2=\bot$} \Return $\bot$ \EndIf
\If{$m_1>m_2$} \textbf{swap} $m_1,m_2$ \EndIf
\State \Return $(m_1,m_2)$
\end{algorithmic}
\end{algorithm}
\begin{remark}\label{rem:jacdeg6}
The restriction to $\deg f=5$ in Algorithm~\ref{alg:jac} concerns only the representation of divisor classes;
Proposition~\ref{prop:jac} holds for both degrees. On an imaginary model, $D_\infty=2\infty$, so every class
$[E-2\infty]$ is determined by the Mumford representation of the affine part of $E$. On a model with $\deg f=6$,
we have $D_\infty=\infty_{w}+\infty_{-w}$, and an effective divisor $E$ may contain a point at infinity, which
$(U,V)$ does not record; such classes need an extra datum, as in the balanced representation of real models.
This case does not arise when $f_6$ is a non-square.
Then the points at infinity are not rational, $\iota_P$ only produces affine points, and $E=\iota_P(m_1)+\iota_P(m_2)$
is the unique effective divisor in its class. Algorithm~\ref{alg:jac} therefore applies verbatim to the Mumford
representation of $E$. When $f_6$ is a nonzero square, the same holds unless one of the two points is a point
$\infty_w$; that case only requires the label $w$ to be returned with $(X-x(R_2),\,y(R_2))$, where the exclusion
test uses $\overline{\infty_w}=\infty_{-w}$.
\end{remark}

The image of $J_P$ is a structured subset of $\Jac(C)(\bbF_q)$: it consists of the
classes of pairs of points in the image of $\iota_P$, and covers about one eighth of the group. As in Elligator,
each of its elements has a unique representative, here a pair of field elements. For hashing, the map
$(m_1,m_2)\mapsto[\iota_P(m_1)+\iota_P(m_2)-D_\infty]$ on all of $\Sstar\times\Sstar$ fits the framework of
Farashahi et al.~\cite{FS}, which turns a well-distributed encoding to the curve into indifferentiable hashing
into the Jacobian.

% \paragraph{Distribution.} The image of $J_P$ is a structured subset of $\Jac(C)(\bbF_q)$, where its elements are the
% classes of pairs of points in the image of $\iota_P$. Every element of the image is represented by a unique pair of
% field elements, as in Elligator, but the representation uses two field elements for an element of a group of order
% about $q^2$, and covers only about one eighth of the group. For hashing, the map
% $(m_1,m_2)\mapsto[\iota_P(m_1)+\iota_P(m_2)-D_\infty]$ on all of $\Sstar\times\Sstar$ fits the framework of
% Farashahi et al.~\cite{FS}, which turns well-distributed encodings to the curve into indifferentiable hashing into
% the Jacobian; whether $\iota_P$ is well distributed in their sense we leave open.

\paragraph{Indistinguishable key exchange.} As an application, we adapt the ephemeral Diffie--Hellman protocol of
Elligator~\cite{Elligator} to the Jacobian, so that the transmitted public keys look like uniformly random strings.
We assume that $\Jac(C)(\bbF_q)$ has prime order $N$, so that every class $D_0\ne0$ generates it. The parties
share $C$, the admissible triple $(P,a_3,D)$, $D_0$ and a hash function $\mathcal H$, and run the following protocol.
\begin{enumerate}[leftmargin=*]
\item \emph{Key generation.} Alice chooses a uniformly random integer $r_A\in\{0,\dots,N-1\}$ and computes
$\mathfrak D_A=r_AD_0$. If $\textsc{DecodeJac}(\mathfrak D_A)=\bot$, she chooses a new $r_A$; otherwise she obtains a pair
$(m_1,m_2)$ with $m_1\le m_2$.
\item \emph{Sending.} Alice sends $\tau_A=(m_1,m_2)$ or $\tau_A=(m_2,m_1)$, each with probability $1/2$.
\item \emph{Receiving.} Bob does the same and sends $\tau_B$. Alice sorts the two entries of $\tau_B$ and applies
$\textsc{EncodeJac}$ to recover Bob's public class $\mathfrak D_B=r_BD_0$; if $\textsc{EncodeJac}$ returns $\bot$, the
message was not produced by the protocol, and she aborts.
\item \emph{Shared key.} Alice computes $k=\mathcal H(r_A\mathfrak D_B)$, and Bob computes $\mathcal H(r_B\mathfrak D_A)$ in the same way. Both equal
$\mathcal H(r_Ar_BD_0)$.
\end{enumerate}
Since the image of $J_P$ contains about one eighth of the Jacobian, step~1 succeeds after about eight attempts on
average.

The protocol hides the keys because every test that an observer can apply behaves in the same way on keys and on
uniformly random pairs of strings. The random order in step~2 removes the only obvious difference: without it,
every key would arrive with $m_1\le m_2$, which a random pair does only half of the time. An observer may sort the
entries itself, but this gains nothing, since sorting a random pair gives the same kind of result. An observer may also sort a pair and map it to the Jacobian with $\textsc{EncodeJac}$. This does not help. For a key, $\textsc{EncodeJac}$ always succeeds. For a uniformly random pair, it fails only if the pair is one of the at
most $n$ excluded pairs, which happens with probability at most $2/n=4/(q+1)$, about $2^{-125}$ for
$q=2^{127}-1$. When it succeeds, it gives a class $\mathfrak D\in\Jac(C)(\bbF_q)$, and since $D_0$ generates the whole
group, every such $\mathfrak D$ is a possible public key. The rare failures are accounted for in the next lemma.

\begin{lemma}\label{lem:dh}
Let $\mathfrak D$ be uniformly distributed on the image of $J_P$, let $(m_1,m_2)=J_P^{-1}(\mathfrak D)$, and let $\tau$ be
$(m_1,m_2)$ or $(m_2,m_1)$, each with probability $1/2$. Then the distribution of $\tau$ is within statistical
distance $3/(n-1)=6/(q-1)$ of the uniform distribution on $\Sstar\times\Sstar$.
\end{lemma}
\begin{proof}
Let $v=1/n^{2}$, $M=|\cN|$, $M'=n(n+1)/2-M\le n$, and write
$x^+=\max(x,0)$. Clearly, $2M\ge n^2-n$. Since $J_P$ is a bijection from $\cN$ onto its image and $\mathfrak D$ is uniformly
distributed on the image, $(m_1,m_2)$ is uniform on $\cN$.
Hence $\pi(a,b)=\Pr[\tau=(a,b)]$ equals $1/M$ on $\cN_0=\{(m,m)\in\cN\}$, since swapping does not change $(m,m)$;
it equals $1/(2M)$ on the set $\cN_1$ of pairs $(a,b)$ with $a\ne b$ and $(\min(a,b),\max(a,b))\in\cN$, since
each order is chosen with probability $1/2$; and it is $0$ on the remaining set $\mathcal{Z}$. Moreover
$|\mathcal{Z}|\le2M'$, since each excluded pair gives at most two ordered pairs. Since both distributions sum to
$1$, the statistical distance is
\[
\sum_{(a,b)\in\Sstar\times\Sstar}\bigl(v-\pi(a,b)\bigr)^+
=|\cN_0|\Bigl(v-\frac1M\Bigr)^+ +|\cN_1|\Bigl(v-\frac1{2M}\Bigr)^+ +|\mathcal{Z}|\,v .
\]
The first term vanishes since $M<n^2$, and the last is at most $2M'/n^2\le2/n$. Since $|\cN_1|\le n^2$ and
$2M-n^2=n-2M'$,
\[
|\cN_1|\Bigl(v-\frac1{2M}\Bigr)^+\le n^2\,\frac{(n-2M')^+}{2Mn^2}\le\frac{n}{n^2-n}=\frac1{n-1}.
\]
Hence the distance is at most $2/n+1/(n-1)\le3/(n-1)$.
\hfill $\square$ \end{proof}

% Since $D_0$ generates $\Jac(C)(\bbF_q)$ and $r_A$ is uniform, step~1 produces a class that is uniform on the image
% of $J_P$, so Lemma~\ref{lem:dh} applies to every transmitted key. We send each entry of $\tau_A$, an integer in
% $\Sstar$, as a bit string. For $q=2^{127}-1$ we have $\Sstar=\{0,\dots,2^{126}-1\}$, so a key is a $252$-bit
% string within statistical distance about $2^{-124}$ of a uniformly random one. An
% observer who sees $s$ keys gains an advantage of at most about $6s/q$. 

%======================================================================
\section{Experiments and Comparison}\label{sec:impl}
%======================================================================

We verified the construction in Magma. Over small fields we tested every statement of Theorem~\ref{thm:main}
and Proposition~\ref{prop:jac} by enumeration. Over the fields of $p=2^{127}-1$ and $p=2^{255}-19$ we ran random
tests on constructed curves. All checks passed.

\paragraph{Exhaustive tests.} We took a random quintic, a random sextic without a rational Weierstrass point and a
random sextic with two rational points at infinity over $\bbF_{103}$, and a random quintic over $\bbF_{3^5}$, each
with an admissible triple from exhaustive search. For each curve we checked identity~\eqref{eq:key}, the
relation $B(t)=G(t-a_3)$ of Appendix~\ref{app:admissible}, condition~\eqref{eq:Pi}, and
Lemma~\ref{lem:parity} for every $t$. Encoding all of $\Sstar$ gives exactly $(q+1)/2$ image points, each with one
preimage. Decode and Encode are mutually inverse between $\Sstar$ and the image, and Decode rejects every other
rational point. For every $t\in\bbF_q$, the fibre $e^{-1}(e(t))$ is $\{t,\sigma(t)\}$, and the fibres of $u_P$ are
as in Proposition~\ref{prop:geom}. All exceptional cases of Algorithm~\ref{alg:encode} occur: the point $P$, points
at infinity, and an orbit on which $B$ vanishes. For the quintic over $\bbF_{103}$, the resultant search of
Section~\ref{sec:admissible} finds the same two admissible triples as the exhaustive search.

For the Jacobian, we encoded all pairs $m_1\le m_2$ on both quintics and compared every output of
Algorithm~\ref{alg:jac} with Magma's group law. Over $\bbF_{103}$ and $\bbF_{3^5}$, $11$ of $1378$ and $29$ of
$7503$ pairs are excluded, and the remaining $1367$ and $7474$ pairs give distinct classes, within the bounds of
Proposition~\ref{prop:jac}. DecodeJac inverts EncodeJac on $\cN$. A class $[R_1+R_2-D_\infty]$ of rational points
is accepted exactly when both points lie in the image of $\iota_P$, and a random class exactly when it lies in the
image of $J_P$.
For $p=2^{127}-1$ and $p=2^{255}-19$, we constructed a quintic and a sextic with an admissible point as in Section~\ref{sec:admissible}; in all four cases the three equations have total
degrees $4$, $3$ and $3$. On these curves, the round trips above passed for random inputs, random points and, on
the quintics, random pairs; $52$ of $120$ random points lay in the image.

Table~\ref{tab:compare} compares our encoding with the earlier
injective encodings recalled in Section~\ref{sec:prelim}.
These apply only to special families of genus-two curves,
namely odd curves~\cite{PAIRING:FouTib10}, a few
Elligator~2 families~\cite{AFRICACRYPT:SBDK17,AFRICACRYPT:SecDia18},
and quasiquadratic curves~\cite{PAIRING:KamLerRen10}.
The first two generally require rational $2$-torsion in
the Jacobian, while the last requires $q\equiv 2\pmod{3}$.
Couveignes and Lercier~\cite{CouveignesLercier2014}
obtained deterministic encodings for a positive proportion
of genus-two curves and also considered degree-three maps
of the kind used here, but did not establish injectivity.

Our encoding works for every odd $q$ on every genus-two
curve with an admissible point, requires no rational
$2$-torsion, and extends to an injective encoding into
the Jacobian with an efficient inverse.
To our knowledge, this is the first injective encoding
to genus-two curves of the general form $y^2=f(x)$,
with $\deg f\in\{5,6\}$, subject only to the existence
of an admissible point and without any congruence
condition on the odd field size~$q$.
% Table~\ref{tab:compare} compares our encoding with the earlier injective encodings of
% Section~\ref{sec:prelim}. These apply only to special families: odd curves~\cite{PAIRING:FouTib10}, a few
% Elligator~2 families~\cite{AFRICACRYPT:SBDK17,AFRICACRYPT:SecDia18} and quasiquadratic
% curves~\cite{PAIRING:KamLerRen10}; the first two mostly force a rational point of order two in the Jacobian. Our
% encoding works for every odd $q$ on every curve with an admissible point, and it extends to the Jacobian. {\blue We are not aware of an earlier injective encoding with explicit inversion to genus-two curves whose
% Jacobian has no rational point of order two.}

\begin{table}[H]
\centering
\caption{Injective encodings to genus-two curves and their Jacobians.}
\label{tab:compare}
\footnotesize
\setlength{\tabcolsep}{2pt}
\renewcommand{\arraystretch}{1.18}
\begin{tabular*}{\linewidth}{@{\extracolsep{\fill}}llcccc@{}}
\toprule
& \multicolumn{3}{c}{\textbf{Conditions}}
& \multicolumn{2}{c}{\textbf{Image size}} \\
\cmidrule(lr){2-4}\cmidrule(l){5-6}
\textbf{Encoding}
& \textbf{Curve family}
& \textbf{Field}
& \textbf{2-torsion}
& \textbf{Curve}
& \textbf{Jacobian} \\
\midrule

FT~\cite{PAIRING:FouTib10}
& $f(-x)=-f(x)$
& $q\equiv3\pmod{4}$
& Required
& $\approx q$
& $\approx q^2/2$ \\
\addlinespace[3pt]

Seck et al.~\cite{AFRICACRYPT:SBDK17,AFRICACRYPT:SecDia18}
& Special families
& See~\cite{AFRICACRYPT:SBDK17}
& See~\cite{AFRICACRYPT:SBDK17}
& $\approx q/2$
& -- \\
\addlinespace[3pt]

KLR~\cite{PAIRING:KamLerRen10}
& $y^2=x^6+x^3+a$
& $q\equiv2\pmod{3}$
& Not required
& $\approx q$
& -- \\

\midrule
\textbf{This work}
& Admissible point
& Any odd $q$
& Not required
& $(q+1)/2$
& $\approx q^2/8$ \\
\bottomrule
\end{tabular*}
\par\smallskip
\parbox{\linewidth}{\scriptsize
All fields have odd characteristic. A dash indicates that
no injective Jacobian encoding is listed.}
\end{table}% \begin{table}[H]\centering\scriptsize\setlength{\tabcolsep}{3pt}
% \caption{Injective encodings to curves of genus two.}\label{tab:compare}
% \begin{tabular*}{\textwidth}{@{\extracolsep{\fill}}P{2.3cm}P{3.1cm}P{1.6cm}P{1.2cm}P{1.2cm}P{1.2cm}@{}}\toprule
% Encoding&Curves&Field&$2$-torsion&Image&Jacobian\\\midrule
% FT~\cite{PAIRING:FouTib10}&odd $f$&$q\equiv3\ (4)$&required&$\approx q$&--\\
% Seck et al.~\cite{AFRICACRYPT:SBDK17,AFRICACRYPT:SecDia18}&a few special families&see~\cite{AFRICACRYPT:SBDK17}&see~\cite{AFRICACRYPT:SBDK17}&$\approx q/2$&--\\
% KLR~\cite{PAIRING:KamLerRen10}&$y^2=x^{2d}+x^d+a$ (one parameter)&see~\cite{PAIRING:KamLerRen10}&--&$\approx q$&--\\
% % Abscissa, §\ref{sec:discussion}&Frobenius $5$-cycle family&$q\equiv\pm1\ (5)$&none&$(q+1)/2$&--\\
% This work&$\deg f\in\{5,6\}$ with an admissible point&any odd $q$&none&$(q+1)/2$&$\approx q^2/8$\\\bottomrule
% \end{tabular*}
% \end{table}

% Table~\ref{tab:compare} summarizes the comparison; the last column gives the size of the image of an injective
% encoding into $\Jac(C)(\bbF_q)$ with explicit inverse. We are not aware of an earlier injective encoding with
% explicit inversion to genus-two curves whose Jacobian has no rational point of order two.

%====================================================================
\section{Conclusion}
%====================================================================
Inspired by Icart's encoding and Elligator Prime, we constructed injective encodings to genus-two curves over finite fields of odd characteristic. Our construction uses a degree-three function with a triple pole at a rational non-Weierstrass point and a reciprocity relation for its discriminant. Together, these yield an injective encoding into about half of the rational points of every hyperelliptic curve with an admissible point, with an explicit inverse. We extend this encoding to the Jacobian, obtaining
an injective encoding of pairs into about one eighth of its rational points. 
% Inspired by Icart's encoding, we constructed injective encodings to curves of genus two that need neither rational
% torsion in the Jacobian nor a special form of the equation. The key ingredients are a function of degree three on
% the curve, whose fibres are controlled by a single quadratic character, and an involution on the parameters.
% Together they give an injective encoding into the curve whose image contains about half of its rational points,
% with explicit encoding and decoding algorithms. Adding two encoded points then gives an injective encoding of pairs into about one eighth of
% the Jacobian, again with explicit algorithms. 
The construction applies to every curve with an admissible point, and such curves,
including curves whose Jacobian has prime order, are easy to construct. Natural next steps are the following:
\begin{enumerate}
\item proving Conjecture~\ref{conj}, that a positive proportion of genus-two curves have an admissible point;
\item extending the construction to characteristic two;
\item showing that $\iota_P$ is well distributed in the sense of~\cite{FS}, which would give indifferentiable hashing into the Jacobian;
\item increasing the image size of our encoding into the Jacobian without imposing additional restrictions on the curve;
      %finding an injective encoding with a larger image in the Jacobian;
\item constructing injective encodings to hyperelliptic curves of genus $g\ge3$ without assumptions on rational torsion in the Jacobian;
\item developing an optimized, constant-time implementation.
\end{enumerate}

\section*{AI Disclosure}
The first author used the AI assistant Claude (Anthropic) to improve the clarity and presentation of the manuscript and the computations of admissible points and he takes full responsibility for its content.

\renewcommand{\bibsection}{\section*{References}}
\bibliographystyle{splncs04nat}
\bibliography{abbrev3,crypto,biblio}

%======================================================================
\appendix
\section{Computations for Section~\ref{sec:admissible}}\label{app:admissible}
%======================================================================
Here, we provide the computations behind Section~\ref{sec:admissible}. We write $F=f(x_0)$ and
$h=f(x_0+X)-F$, and recall that $A=A_0+a_3X^3$ with
\[
A_0\equiv y_0+\frac{h}{2y_0}-\frac{h^2}{8y_0^3}\pmod{X^3}.
\]

\paragraph{Eliminating $y_0$.} Put $\nu=8y_0F$. Since $y_0^2=F$, we have
\[
\nu y_0=8F^2,\qquad \nu\,\frac{h}{2y_0}=4Fh,\qquad \nu\,\frac{h^2}{8y_0^3}=\frac{Fh^2}{y_0^2}=h^2 .
\]
Hence $A_0'=\nu A_0\equiv8F^2+4Fh-h^2\pmod{X^3}$, and $\nu^2=64F^3$. Put $b=\nu a_3$, $A'=\nu A=A_0'+bX^3$ and
$C'=\nu^2C_P=(A'^2-64F^3f(x_0+X))/X^3$. These are polynomials in $X$ whose coefficients are polynomials in $x_0$
and $b$. For $t'=\nu t$ we have
\[
\nu^2Q_t=t'^2X^3-2t'A'+C'=:Q'_{t'} .
\]
The discriminant of a cubic is homogeneous of degree $4$ in its coefficients, so $B'(t')=\Disc_X(Q'_{t'})$
satisfies $B'(t')=\nu^8B(t'/\nu)$. A direct substitution shows that $B$ satisfies~\eqref{eq:Pi} with $D$ if and
only if $B'$ satisfies~\eqref{eq:Pi} with $\tilde D=\nu^2D$. Since $\chi(\tilde D)=\chi(D)$, we may work with $B'$ and $\tilde D$,
and recover $D=\tilde D/\nu^2$ at the end. Below we write $\beta_i$ for the coefficients of $B'$.

\paragraph{Dependence on $t'-b$.} Put $C_0'=(A_0'^2-64F^3f(x_0+X))/X^3$. Then $C'=C_0'+2bA_0'+b^2X^3$, and
therefore
\[
Q'_{t'}=(t'-b)^2X^3-2(t'-b)A_0'+C_0' .
\]
So $Q'_{t'}$ depends on $t'$ and $b$ only through $z=t'-b$. Hence $B'(t')=G(t'-b)$ for a polynomial
$G(z)=\sum_{j=0}^6\gamma_jz^j$ whose coefficients $\gamma_j$ depend on $x_0$ alone. Expanding,
\[
\beta_i=\sum_{j=i}^{6}\binom ji(-b)^{j-i}\gamma_j ,
\]
so $\beta_i$ has degree at most $6-i$ in $b$. This is the algebraic form of Remark~\ref{rem:normal}.

\paragraph{Degrees in $x_0$.} Let $f$ be a quintic. The coefficient of $X^k$ in $f(x_0+X)$ has degree $5-k$ in
$x_0$, and $F$ has degree $5$. Hence the coefficient of $X^k$ in $A_0'$ has degree at most $10-k$, for
$k\le2$. The coefficient of $X^k$ in $C_0'$ is the coefficient of $X^{k+3}$ in $A_0'^2-64F^3f(x_0+X)$, so it has
degree at most $17-k$, for $k\le3$; for $k=3$ it vanishes, since $A_0'^2$ has degree at most $4$ in $X$ and
$\deg f=5$. Give $z$ the weight $7$ and $x_0$ the weight $1$. Then the coefficient of $X^k$ in $Q'_{t'}$ has
weighted degree at most $17-k$: the leading coefficient is $z^2$, of weight $14$. Every monomial
of~\eqref{eq:disc} has weighted degree $62$ when the coefficients of $X^3,X^2,X,1$ have weights $14,15,16,17$. Hence $G$ has weighted
degree at most $62$, that is, $\deg\gamma_j\le62-7j$. Giving $b$ the weight $7$ as well, we get
$\deg_{x_0}\beta_i\le62-7i$. For a sextic, the same argument with weights $18,19,20,21$ for these coefficients and weight
$9$ for $z$ and $b$ gives $\deg_{x_0}\beta_i\le78-9i$. For generic curves these bounds are attained.

\paragraph{Eliminating $D$ and $a_3$.} The third equation of~\eqref{eq:Pi3} gives $\tilde D=\beta_2/\beta_4$. Substituting
it into the other two gives
\[
E_1=\beta_1\beta_4^2-\beta_2^2\beta_5=0,\qquad E_2=\beta_0\beta_4^3-\beta_2^3\beta_6=0 .
\]
For a quintic, the bounds above give $\deg_{x_0}E_1\le123$ and $\deg_{x_0}E_2\le164$. The naive bounds in $b$ are
$9$ and $12$. Table~\ref{tab:elim} lists the degrees that we observe for generic curves; the degrees in $b$, and
for sextics also in $x_0$, are smaller because of cancellation. The resultant $\Res_b(E_1,E_2)$ is a polynomial in
$x_0$. With the observed degrees in $b$, its degree is at most $9\cdot123+6\cdot164=2091$ for a quintic, and we
observe $1665$. It is divisible by $f(x_0)^{153}$. The roots of
$f$ are the abscissas with $y_0=0$, where $\nu=0$ and the scaled equations degenerate; these points are excluded
anyway. The remaining factor has degree $900$ for both quintics and sextics. It has further repeated factors,
which we do not remove.
\begin{table}[H]\centering\small
\caption{Degrees for random curves over $\bbF_{2^{31}-1}$.}
\label{tab:elim}
\begin{tabular}{@{}lcc@{}}\toprule
&$\deg f=5$&$\deg f=6$\\\midrule
$(\deg_{x_0},\deg_b)$ of $\beta_i$&$(62-7i,\ 6-i)$&$(78-9i,\ 6-i)$\\
$(\deg_{x_0},\deg_b)$ of $E_1$&$(123,6)$&$(144,6)$\\
$(\deg_{x_0},\deg_b)$ of $E_2$&$(164,9)$&$(195,9)$\\
degree of $\Res_b(E_1,E_2)$&$1665$&$1818$\\
power of $f(x_0)$ dividing it&$153$&$153$\\
degree of the remaining factor&$900$&$900$\\\bottomrule
\end{tabular}
\end{table}
\paragraph{Recovering $a_3$ and $D$.} For a root $x_0$ of the remaining factor, we compute
$\gcd\bigl(E_1(x_0,b),E_2(x_0,b)\bigr)$ in $\bbF_q[b]$. If $F$ is not a square, the root belongs to the quadratic
twist and is discarded. Otherwise we take $y_0=\pm\sqrt F$, so that $\nu=8y_0F$, and each root $b$ gives
$a_3=b/\nu$, $\tilde D=\beta_2/\beta_4$ and $D=\tilde D/\nu^2=\tilde D/(64F^3)$; if $\beta_4=0$, we solve the
first two equations of~\eqref{eq:Pi3} for $\tilde D$ instead. We keep $(P,a_3,D)$ if $D$ is a non-square and
$B\ne0$. The two signs of $y_0$ give the triples $(P,a_3,D)$ and $(\Pb,-a_3,D)$.
\paragraph{Constructing curves.} With $x_0=0$ and $A$ fixed, the coefficients of $Q_t=t^2X^3-2tA+C_P$ are affine in
$k_0,k_1,k_2$. Hence $B$ has degree at most $4$ in $(k_0,k_1,k_2)$. For random choices of $A$ and $D$, the three
equations of~\eqref{eq:Pi3} have total degrees $4$, $3$ and $3$, both for quintics and for sextics. By B\'ezout's
theorem they have at most $4\cdot3\cdot3=36$ isolated solutions. Eliminating $k_2$ and then $k_1$ by resultants
gives a polynomial of degree $81$ in $k_0$, which also contains extraneous roots. For each of its roots in
$\bbF_q$, we recover $k_1$ and $k_2$ by back-substitution and check the three equations.

\paragraph{Verification.} We computed the degrees in Table~\ref{tab:elim} over $\bbF_p$, $p=2^{31}-1$, for three
random quintics and three random sextics, and the degrees of the construction for random choices of $A$ and $D$.
All runs gave the same degrees. The total degrees $4$, $3$ and $3$ also occur in all four constructions of
Section~\ref{sec:impl}, and the relation $B(t)=G(t-a_3)$ holds in all our tests.

\end{document}